\documentclass[11pt]{article}

\usepackage[numbers]{natbib}
\usepackage{amsmath}
\usepackage{amssymb,mathrsfs}
\usepackage{amsthm}
\usepackage{xcolor}
\usepackage{array}
\usepackage{booktabs}
\usepackage{tabularx}
\usepackage{caption}
\usepackage{hyperref}
\usepackage{algorithm}
\usepackage{algpseudocode}
\usepackage{enumitem}\usepackage[margin=1in]{geometry}

\hypersetup{colorlinks=true,citecolor=blue,linkcolor=blue,hypertexnames=false}
\allowdisplaybreaks

\newcommand{\paperTitle}{The Optimal Constant for the Kadison–Singer Problem}
\newcommand{\paperAuthor}{Zhao Song\thanks{\texttt{magic.linuxkde@gmail.com}. The authors would like to thank Josh Alman, Brayden Letwin, Victor Reis, Eleanor M. Song, Lichen Zhang, and Ruizhe Zhang for very helpful discussions.} \and Song Yue }

\DeclareMathOperator{\supp}{supp}

\DeclareMathOperator{\rank}{rank}
\newcommand{\E}{\mathbb E}
\newcommand{\R}{\mathbb R}
\DeclareMathOperator{\tr}{tr}
\newcommand{\C}{\mathbb{C}} 
\newcommand{\Disc}{\operatorname{Disc}}
\newcommand{\Var}{\operatorname{Var}}
\renewcommand{\d}{\mathrm{d}}

\theoremstyle{plain}
\newtheorem{theorem}{Theorem}[section]
\newtheorem{lemma}[theorem]{Lemma}
\newtheorem{definition}[theorem]{Definition}

\theoremstyle{definition}

\begin{document}

\date{}
\title{\paperTitle}
\author{\paperAuthor}
\maketitle

\begin{abstract}
The Kadison--Singer problem~\cite{ks59} was proposed in 1959 and resolved by Marcus, Spielman, and Srivastava~\cite{mss15b} in 2013.

The Kadison--Singer problem has many equivalent formulations. In this work, we consider two major formulations in discrepancy theory.

The first is Weaver's partition formulation~\cite{wea04}. If $u_1,\ldots,u_n\in\C^d$ satisfy $\sum_{i=1}^n u_i u_i^*=I_d$ and $\|u_i\|^2\leq\epsilon$ for every $i$, there is a partition of $[n]$ into two sets $S_1$ and $S_2$ such that $
 \max_{j\in[2]}\|\sum_{i\in S_j}u_i u_i^*-\frac{1}{2} I_d\|\leq C_{\mathrm W}\sqrt\epsilon.
$

The second is the rank-one matrix signing formulation of Kyng, Luh, and Song~\cite{kls20}. For rank-one Hermitian matrices $A_1,\ldots,A_n\in\C^{d\times d}$, there are signs $\varepsilon_1,\ldots,\varepsilon_n\in\{-1,1\}$ such that
$
 \|\sum_{i=1}^n\varepsilon_i A_i\|\leq C_{\mathrm{KLS}}\|\sum_{i=1}^n A_i^2\|^{1/2} 
$. 

For the Weaver's partition formulation, we prove that the optimal constant is $1$.

For the KLS rank-one matrix signing formulation, we prove that the optimal constant is $2$. 

We resolve an open problem posed in Song's Ph.D. thesis~\cite{son19}.

\end{abstract}
\newpage

\section{Introduction}

In 1959, Kadison and Singer~\cite{ks59} posed their question on the uniqueness of pure-state extensions. Anderson~\cite{and79} gave an equivalent formulation in terms of matrix paving. His conjecture asks whether the coordinates of every zero-diagonal Hermitian matrix can be partitioned so that each principal block has operator norm at most a prescribed fraction of the norm of the matrix, with the number of parts depending only on that fraction. Akemann and Anderson~\cite{aa91} reduced the problem to their two-part paving conjecture. It asks whether every orthogonal projection with sufficiently small diagonal entries admits a partition of its coordinates into two sets such that both principal blocks have norm at most a universal constant strictly below one.

Weaver~\cite{wea04} reformulated this conjecture as a vector partition problem. If $u_1,\ldots,u_n\in\C^d$ satisfy $\sum_{i=1}^n u_i u_i^*=I_d$, then their Gram matrix is an orthogonal projection with diagonal entries $\|u_i\|^2$. Its principal submatrix indexed by $S\subseteq[n]$ has the same norm as $\sum_{i\in S}u_i u_i^*$. Thus Weaver's conjecture $\mathrm{KS}_2$ asks whether there are absolute constants $\alpha>0$ and $c<1$ such that every such family with $\max_i\|u_i\|^2\leq\alpha$ admits a partition $[n]=S_1\sqcup S_2$ satisfying
\[
 \|\sum_{i\in S_j}u_i u_i^*\|\leq c\quad\text{for }j=1,2.
\]
Here and throughout, $[m]:=\{1,\ldots,m\}$ and $\|\cdot\|$ denotes the operator norm for matrices.

Marcus, Spielman, and Srivastava~\cite{mss15b} proved Weaver's conjecture by the method of interlacing polynomials, thereby resolving the Kadison--Singer problem. If $\sum_{i=1}^n u_i u_i^*=I_d$ and $\epsilon:=\max_i\|u_i\|^2$, there is a partition $[n]=S_1\sqcup S_2$ satisfying
\[
 \|\sum_{i\in S_j}u_i u_i^*\|\leq \tfrac12+C_{\mathrm W}\sqrt{\epsilon}
 \quad\text{for }j=1,2.
\]
Here $C_{\mathrm W}$ is the least universal constant in this inequality. The MSS bound $(1/\sqrt{2}+\sqrt{\epsilon})^2$ gives $C_{\mathrm W}\leq 1+1/\sqrt{2}$. Bownik, Casazza, Marcus, and Speegle~\cite{bcms19} proved $C_{\mathrm W}\leq\sqrt{2}$.

In the equivalent signing formulation, let $C_1$ be the least universal constant such that every such family admits signs $\varepsilon_i\in\{-1,1\}$ satisfying
\[
 \|\sum_{i=1}^n\varepsilon_i u_i u_i^*\|\leq C_1\sqrt{\epsilon}.
\]
Since the two parts sum to $I_d$ and their difference is the signed sum, $C_1=2C_{\mathrm W}$.

Let $C_0$ denote the optimal universal constant in the variance bound of Kyng, Luh, and Song~\cite{kls20} for rank-one matrix discrepancy. In the signing case, for any Hermitian matrices $A_1,\ldots,A_n\in\C^{d\times d}$ of rank at most one, there are signs $\varepsilon_1,\ldots,\varepsilon_n\in\{-1,1\}$ such that
\[
 \|\sum_{i=1}^n\varepsilon_i A_i\|\leq C_0\|\sum_{i=1}^n A_i^2\|^{1/2}.
\]
Kyng, Luh, and Song proved $C_0\leq4$.

The above formulation is a special case of KLS formulation. In fact, their theorem also allows each coefficient to take values in an arbitrary finite subset of $\R$. Let $A_i:=u_i u_i^*$ for $u_i\in\C^d$, and let $\xi_1,\ldots,\xi_n$ be independent real random variables with finite support. The discrepancy is the smallest error in approximating $\sum_{i=1}^n\E[\xi_i]A_i$ by choosing one value from each support. Define the discrepancy and its variance parameter by
\begin{align}\label{eq:main}
 \Disc(A;\xi):=\min_{\varepsilon_i\in\supp(\xi_i)}
 \|\sum_{i=1}^n(\varepsilon_i-\E[\xi_i])A_i\|, ~~~~
\sigma(A;\xi)^2:=\|\sum_{i=1}^n\Var[\xi_i]A_i^2\|.
\end{align}
In this formulation, $C_0$ is the least $C\geq0$ such that $\Disc(A;\xi)\leq C\sigma(A;\xi)$ for every such family in every dimension. Xie, Xu, and Zhu~\cite{xxz21} proved $\sqrt{2}\leq C_0\leq3$. Zhang and Zhang~\cite{zz23} extended the bound of Kyng, Luh, and Song to vectors of hyperbolic rank at most one in a closed hyperbolicity cone.

Closing the gap between the upper and lower bounds for the Kadison--Singer constant is  mentioned as an interesting open problem in \cite{son19}.

Three recent independent and concurrent works~\cite{ej26,k26,sy26} give polynomial-time algorithms for the Kadison--Singer problem, achieving constants $13$, $35$, and $3.34$, respectively.

\subsection{Our results}\label{sec:our_results}

We state our results as follows.

\begin{theorem}[Informal versions of Theorem~\ref{thm:ub_main}
and Theorem~\ref{thm:lower_main}, KLS formulation]\label{thm:intro_main}
Let $\Disc(A;\xi)$ and $\sigma(A;\xi)$ be defined as Eq.~\eqref{eq:main}. 
Let $C_0$ be the least $C\geq0$ for which
$\Disc(A;\xi)\leq C\sigma(A;\xi)$ holds for every finite family
$A_i:=u_i u_i^*$, with $u_i\in\C^d$, in every dimension $d$, and every
choice of independent finitely supported real random variables $\xi_i$.
Then $C_0=2$.
\end{theorem}
This improves the upper bound of Xie, Xu, and Zhu~\cite{xxz21} from $3$
to $2$ and their lower bound from $\sqrt2$ to $2$. It would be interesting to close the gaps between the upper and lower constants for other discrepancy problems, such as Spencer's problem~\cite{rs26} (optimal constant is $[1,3]$), the matrix Spencer problem~\cite{sz26} (optimal constant is $[2,8]$), and the Koml\'os problem~\cite{gfl26b, gfl26a} (optimal constant is less than $8$).

Next, we consider independent symmetric signs and isotropic families,
with discrepancy measured on the $\sqrt\epsilon$ scale.

\begin{theorem}[Informal versions of Theorem~\ref{thm:ub_main}
and Theorem~\ref{thm:eps_main}, isotropic rank-one matrix signing]\label{thm:intro_epsilon_lower}
Let $C_1$ be the least $C\geq0$ for which
$\Disc(A;\xi)\leq C\sqrt\epsilon$ holds for every finite family
$A_i:=u_i u_i^*$, with $u_i\in\C^d$, in every dimension $d$, satisfying
$\sum_{i=1}^n A_i=I_d$, where
$\epsilon:=\max_{i\in[n]}\|u_i\|^2$ and the $\xi_i$ are independent
symmetric signs. Then $C_1=2$.
\end{theorem}

Finally, we express the signing bounds in Weaver's two-partition formulation.

\begin{theorem}[Informal versions of Theorem~\ref{thm:ub_main}
and Theorem~\ref{thm:eps_partition}, Weaver's formulation]\label{thm:intro_weaver}
Let $C_{\mathrm W}$ be the least $C\geq0$ such that every finite family
$A_i:=u_i u_i^*$, with $u_i\in\C^d$, in every dimension $d$, satisfying
$\sum_{i=1}^n A_i=I_d$ admits a partition
$[n]=S_1\sqcup S_2$ with
$
 \max_{j\in[2]}\|\sum_{  i\in S_j} A_i\|
 \leq\frac{1}{2}+C\sqrt\epsilon,
$ where $ \epsilon:=\max_{i\in[n]}\|u_i\|^2.
$
Then $C_W =1$.
\end{theorem}

\begin{table}[!ht] 
\caption{Bounds for the optimal universal constant $C_0$ in
$\Disc(A;\xi)\leq C_0\sigma$.}
\label{tab:intro_history}
\centering
\begin{tabular}{|l|l|l|l|l|}
\hline
\textbf{Year} & \textbf{Authors} & \textbf{Reference} & \textbf{U/L} & \textbf{$C_0$}\\
\hline
2020 & Kyng, Luh, and Song & \cite{kls20} & U & $4$\\
2021 & Xie, Xu, and Zhu & \cite{xxz21} & U & $3$\\
2021 & Xie, Xu, and Zhu & \cite{xxz21} & L & $\sqrt{2}$\\
2026 & This paper & Theorem~\ref{thm:ub_main} & U & $2$\\
2026 & This paper & Theorem~\ref{thm:lower_main} & L & $2$\\
\hline
\end{tabular}
\end{table}

\begin{table}[!ht] 
\caption{Bounds for the optimal universal constant $C_1$ in
$\Disc(A;\xi)\leq C_1\sqrt\epsilon$ for independent symmetric signs,
with $\sum_{i=1}^n A_i=I$ and
$\epsilon:=\max_{i\in[n]}\|A_i\|\leq1$. }
\label{tab:intro_epsilon_history}
\centering
\begin{tabular}{|l|l|l|l|l|}
\hline
\textbf{Year} & \textbf{Authors} & \textbf{Reference} & \textbf{U/L} & \textbf{$C_1$}\\
\hline
2015 & Marcus, Spielman, and Srivastava & \cite{mss15b} & U & $2+\sqrt2$\\
2020 & Kyng, Luh, and Song & \cite{kls20} & U & $4$\\
2021 & Xie, Xu, and Zhu & \cite{xxz21} & U & $3$\\
2026 & This paper & Theorem~\ref{thm:ub_main} & U & $2$\\
2026 & This paper & Theorem~\ref{thm:eps_main} & L & $2$\\
\hline
\end{tabular}
\end{table}

\begin{table}[!ht] 
\caption{Bounds for the optimal universal constant $C_W$ in Weaver's
 two-partition inequality.}
\label{tab:intro_weaver_history}
\centering
\begin{tabular}{|l|l|l|l|l|}
\hline
\textbf{Year} & \textbf{Authors} & \textbf{Reference} & \textbf{U/L} & \textbf{$C_W$}\\
\hline
2015 & Marcus, Spielman, and Srivastava & \cite{mss15b} & U & $1+1/\sqrt2$\\
2019 & Bownik, Casazza, Marcus, and Speegle & \cite{bcms19} & U & $\sqrt{2}$\\
2020 & Kyng, Luh, and Song & \cite{kls20} & U & $2$\\
2021 & Xie, Xu, and Zhu & \cite{xxz21} & U & $1.5$\\
2026 & This paper & Theorem~\ref{thm:ub_main} & U & $1$\\
2026 & This paper & Theorem~\ref{thm:eps_partition} & L & $1$\\
\hline
\end{tabular} 
\end{table}
 
\section{Preliminaries}

We state several tools from previous work.
\begin{lemma}[Ternary determinantal representation {\cite[Theorem 8]{lpr05}}]\label{lem:preli_ternary_representation}
Let $m\ge1$ and let $F\in\R[x,u,t]$ be homogeneous of degree $m$.
Suppose $F(1,0,0)=1$ and $x\mapsto F(x,u,t)$ is real-rooted for every
$(u,t)\in\R^2$.
Then there are real symmetric $m\times m$ matrices $A,T$ such that
\[
 F(x,u,t)=\det(xI_m+uA+tT).
\]
No irreducibility assumption on $F$ is required.
\end{lemma}
\begin{proof}
Define $q(u,t):=F(1,u,t)$ and $r:=\deg q\le m$.
For real $u,t$ and $s\in\C\setminus\{0\}$, homogeneity gives
$q(su,st)=s^mF(s^{-1},u,t)$.
Thus every zero of $s\mapsto q(su,st)$ is real, and $q(0,0)=1$.
If $r\ge1$, the cited theorem gives real symmetric matrices $A_0,T_0$ of order $r$
with $q(u,t)=\det(I_r+uA_0+tT_0)$.
Pad them with zero blocks to order $m$, obtaining $A,T$; if $r=0$,
then $q=1$. In this case, let $A:=0$ and $T:=0$.
For $x\ne0$, homogeneity now gives
\[
 F(x,u,t)=x^m q(u/x,t/x)=\det(xI_m+uA+tT).
\]
Both sides are polynomials, so the identity also holds at $x=0$.
\end{proof}

\begin{lemma}[Hyperbolicity cones and polarization {\cite{gar59}}]\label{lem:preli_garding}
Let $V$ be a finite-dimensional real vector space and let $p:V\to\R$
be a homogeneous polynomial of degree $m\ge1$.
Suppose $p(u)>0$ and $t\mapsto p(w+tu)$ is real-rooted for every $w\in V$.
Let $C$ be the connected component of $\{w\in V:p(w)>0\}$ containing $u$,
and let $\widetilde p$ be the symmetric $m$-linear polarization normalized by
$\widetilde p(w,\ldots,w)=p(w)$.
\begin{enumerate}[label=\textup{(\alph*)},ref=\alph*,nosep]
\item\label{lem:preli_garding_a} $C$ is an open convex cone.
\item\label{lem:preli_garding_b} For each $v\in C$, $p$ is hyperbolic in $v$, so $t\mapsto p(w+tv)$ is real-rooted for every $w\in V$.
\item\label{lem:preli_garding_c} $\widetilde p(Y_1,\ldots,Y_m)>0$ if all $Y_j\in C$, and $\widetilde p(Y_1,\ldots,Y_m)\ge0$ if all $Y_j\in\overline C$.
\end{enumerate}
\end{lemma}
\begin{proof}

{\bf Proof of Part (a).} G{\aa}rding's cone theorem states that $C$ is an open convex cone.

{\bf Proof of Part (b).} The change-of-direction assertion of the same theorem gives hyperbolicity in every $v\in C$.

{\bf Proof of Part (c).} G{\aa}rding's polarized inequality gives
\[
 \widetilde p(Y_1,\ldots,Y_m)\ge\prod_{j=1}^m p(Y_j)^{1/m}>0
 \qquad(Y_1,\ldots,Y_m\in C).
\]
For $Y_j\in\overline C$, choose $Y_{j,\nu}\in C$ with
$Y_{j,\nu}\to Y_j$ as $\nu\to\infty$.
Apply the open-cone inequality to $Y_{1,\nu},\ldots,Y_{m,\nu}$ and pass
to the limit using continuity of $\widetilde p$.
This proves nonnegativity on the closed cone.
\end{proof}

\begin{lemma}[Common interlacing {\cite[Lemma 4.5]{mss15a}}]\label{lem:preli_common_interlacing}
Let $k\ge1$ and let $f_1,\ldots,f_k\in\R[x]$ have degree $q\ge2$
and positive leading coefficients.
Then they have a common interlacing if and only if every convex combination
$\sum_{j=1}^k\alpha_jf_j$, with $\alpha_j\ge0$ and $\sum_j\alpha_j=1$,
is real-rooted.
Here a common interlacing is a real-rooted polynomial $g$ of degree $q-1$
such that each $f_j$ is real-rooted and its ordered roots
$\beta_{j,1}\le\cdots\le\beta_{j,q}$ and the ordered roots
$a_1\le\cdots\le a_{q-1}$ of $g$ satisfy
\[
 \beta_{j,\ell}\le a_\ell\le\beta_{j,\ell+1}
 \qquad(1\le j\le k,\ 1\le\ell<q).
\]
All roots are counted with multiplicity.
\end{lemma}
\begin{proof}
The cited characterization uses real-rootedness of every nonzero
nonnegative linear combination of the $f_j$.
For $\lambda_j\ge0$, let $s:=\sum_j\lambda_j$. If $s>0$, then
\[
 \sum_j\lambda_jf_j=s\sum_j(\lambda_j/s)f_j.
\]
Multiplication by the positive scalar $s$ does not change the roots.
Thus that condition is equivalent to real-rootedness of every convex
combination, proving the stated formulation.
\end{proof}

We use two stability properties of Borcea and Br{\"a}nd{\'e}n~\cite[Propositions~2.2 and~2.4]{bb08}.
Specializing a variable of a real stable polynomial to a real number preserves real stability unless the result is identically zero.
If $M$ is Hermitian and $C_1,\ldots,C_m$ are positive semidefinite $d\times d$ matrices, then $\det(xI_d+M+\sum_{j=1}^m z_j C_j)$ is real stable in $x,z_1,\ldots,z_m$.

\begin{definition}[The doubled polynomial]\label{def:doubled_polynomial}
Let $d\geq1$ and $n\geq0$, and let $B_1,\ldots,B_n$ be positive semidefinite $d\times d$ matrices of rank at most one.
On the real vector space $\mathcal H_d$ of
Hermitian $d\times d$ matrices, use the trace inner product and define
\[
 D_B f(X):=\frac{\d}{\d t}f(X+tB)\vert_{t=0},\qquad
 \mathscr{V}(T):=\sum_{i=1}^n B_i T B_i,
\]
\[
 H(X):=\prod_{i=1}^n(1-\tfrac12D_{B_i}^2)\det(X)^2,
 \qquad P(x):=H(xI_d).
\]
For $H(X)>0$, define
\[
 G(X):=\tfrac12\nabla\log H(X),\qquad G_x:=G(xI_d).
\]
\end{definition}

\section{Upper bound for the KLS formulation}
\subsection{Main result}

\begin{theorem}[Two standard deviations suffice]\label{thm:ub_main}
Let $d\ge1$ and $n\ge0$, let $u_1,\ldots,u_n\in\C^d$, and let
$\xi_1,\ldots,\xi_n$ be independent finitely supported real random variables.
Define
\[
 \sigma:=\|\sum_{i=1}^n\Var[\xi_i](u_i u_i^*)^2\|^{1/2}.
\]
Then there exist $\varepsilon_i\in\supp\xi_i$, $i\in[n]$, such that
\[
 \|\sum_{i=1}^n(\varepsilon_i-\E[\xi_i])u_i u_i^*\|\le2\sigma.
\]
\end{theorem}
\begin{proof}

Define $A_i:=u_i u_i^*$ and
\[
 \mu_i:=\E[\xi_i],\qquad \tau_i:=\sqrt{\Var[\xi_i]},\qquad
 B_i:=\tau_i A_i,\qquad V:=\sum_{i=1}^n B_i^2.
\]
Then $\sigma=\|V\|^{1/2}$.
All matrix norms are operator norms. Let $H,P,G,G_x$ and $\mathscr{V}$ be as in Definition~\ref{def:doubled_polynomial} for these $B_i$.
Lemma~\ref{lem:ub_gradient_domain} shows that $P$ is monic, even, and
real-rooted of degree $2d$.
Define $r:=\lambda_{\max}(P)$.
The same lemma gives $G_x\succ0$ for every $x>r$.
For such $x$, we have
\[
 xG_x-\sum_{i=1}^n B_iD_{B_i}G(xI_d)-2\mathscr{V}(G_x)G_x=I_d.
\]
This identity follows from Lemma~\ref{lem:ub_gradient_identity}(\ref{lem:ub_gradient_identity_a}) at $X=xI_d$.
For every Hermitian $g\succ0$ and real $x$ satisfying $xI_d\succeq g^{-1}+\mathscr{V}(g)$, we have
\begin{equation}\label{eqn:ub_probe_comparison}
 x>r,\qquad 0\prec G_x\preceq g.
\end{equation}
Both conclusions follow from Lemma~\ref{lem:ub_doubled_comparison}.
We will show
\[
 r\le2\sigma,
\]
with strict inequality when $\sigma>0$.

Suppose first that $\sigma>0$ and define $g:=I_d/\sigma$. Since
$\mathscr{V}(I_d)=V\preceq\sigma^2I_d$,
\[
 g^{-1}+\mathscr{V}(g)=\sigma I_d+\frac{V}{\sigma}\preceq2\sigma I_d.
\]
Eq.~\eqref{eqn:ub_probe_comparison} with $x=2\sigma$ therefore gives
$r<2\sigma$. Lemma~\ref{lem:ub_support_selection} supplies original
support values with discrepancy at most $r$, hence strictly less than $2\sigma$.

If $\sigma=0$, then $V=0$ and positivity of its summands gives $B_i=0$
for every $i$. Thus $H(X)=\det(X)^2$ and $r=0$.
For each $i$, either $A_i=0$ or $\tau_i=0$; in the latter case every point
of $\supp(\xi_i)$ equals $\mu_i$.
Consequently every support choice has discrepancy zero.
\end{proof}

\subsection{Polynomial and gradient properties}

The doubled polynomial is obtained by differentiating a product of determinants and then specializing the auxiliary variables. Real stability lets us track the roots through both operations.

\begin{lemma}[Stability under the required operators]\label{lem:ub_stability}
A nonzero real polynomial is called real stable if it has no zero when all
of its variables have positive imaginary parts.
\begin{enumerate}[label=\textup{(\alph*)},ref=\alph*,nosep]
\item\label{lem:ub_stability_a} If $p$ is real stable and $c\in\R$, then $(1+c\partial_j)p$ is real stable.
\item\label{lem:ub_stability_b} Specializing variables to real numbers preserves real stability unless the result is identically zero.
\item\label{lem:ub_stability_c} For Hermitian $M$, positive semidefinite $C_1,\ldots,C_m$, and $a_1,\ldots,a_m\ge0$, the polynomial
\[
 \prod_{j=1}^m(1-a_j\partial_{z_j}^2)
 \det(xI_d+M+\sum_j z_j C_j)
 \det(xI_d-M+\sum_j z_j C_j)\vert_{z=0}
\]
is monic and real-rooted of degree $2d$.
\end{enumerate}
\end{lemma}
\begin{proof}

{\bf Proof of Part (a).} Fix the other variables in the open upper half-plane and regard $p$ as a
polynomial in $z_j$. It is a nonzero constant or has roots $\rho_h$ with
$\operatorname{Im}\rho_h\le0$. In the latter case,
\[
 \frac{\partial_jp}{p}=\sum_h\frac{1}{z_j-\rho_h}
\]
has strictly negative imaginary part when $\operatorname{Im}z_j>0$.
For nonzero real $c$, it therefore cannot equal $-1/c$.
The constant case and $c=0$ are immediate. This proves part~(\ref{lem:ub_stability_a}).

{\bf Proof of Part (b).} The specialization claim follows by approaching each real value
from the upper half-plane and applying Hurwitz's theorem to the resulting
locally uniform polynomial limit.

{\bf Proof of Part (c).} When $x,z_1,\ldots,z_m$ have positive imaginary parts, both matrices inside
the determinants in part~(\ref{lem:ub_stability_c}) have positive definite
imaginary part. They are consequently nonsingular, so the product is real
stable. Each operator factors as
\[
 1-a_j\partial_{z_j}^2
  =(1-\sqrt{a_j}\partial_{z_j})(1+\sqrt{a_j}\partial_{z_j}).
\]
Apply part~(\ref{lem:ub_stability_a}) to these factors and use part~(\ref{lem:ub_stability_b}) to specialize $z=0$.
The coefficient of $x^{2d}$ remains one throughout, excluding the zero
polynomial. A univariate real polynomial with no root in the upper
half-plane has only real roots, by conjugation.
\end{proof}

Above the largest root, the doubled polynomial is positive and we can study its logarithmic gradient. The trace of this matrix gives the logarithmic derivative of the univariate polynomial along scalar matrices.

\begin{lemma}[The gradient above the largest root]\label{lem:ub_gradient_domain}
Let $B_1,\ldots,B_n$ be positive semidefinite matrices of rank at most one,
and let $H,P,G$ be as in Definition~\ref{def:doubled_polynomial}.
\begin{enumerate}[label=\textup{(\alph*)},ref=\alph*,nosep]
\item\label{lem:ub_gradient_domain_a} $P$ is monic, even, and real-rooted of degree $2d$. Its largest root $r$ satisfies $r\ge0$.
\item\label{lem:ub_gradient_domain_b} For every $x>r$, $H(xI_d)>0$ and $G_x\succ0$. The map $x\mapsto G_x$ is continuous on $(r,\infty)$.
\item\label{lem:ub_gradient_domain_c} For the fixed family, $G_x=x^{-1}I_d+O(x^{-3})$ in operator norm as $x\to\infty$.
\item\label{lem:ub_gradient_domain_d} For every $x>r$, $\displaystyle\tr[G_x]=\frac{P'(x)}{2P(x)}$.
\end{enumerate}
\end{lemma}
\begin{proof}

{\bf Proof of Part (a).} Lemma~\ref{lem:ub_stability}, with $M=0$ and $a_j=1/2$, proves real-rootedness
and monicity. Every nonconstant differential term in $H$ lowers the degree
of $\det(X)^2$ by an even number. Therefore $P$ contains only even powers,
has degree $2d$, and has nonnegative largest root.

{\bf Proof of Part (b).} Monicity gives $H(xI_d)=P(x)>0$
for $x>r$.

To prove strict positivity of $G_x$, fix a unit vector $v\in\C^d$
and define the homogeneous ternary polynomial
\[
 F(x,u,t):=\prod_i(1-\tfrac{t^2}{2}D_{B_i}^2)
                \det(xI_d+uvv^*)^2.
\]
For fixed real $u,t$, the polynomial
$\det(xI_d+uvv^*+\sum_i z_iB_i)^2$ is real stable: its matrix has
positive definite imaginary part whenever $x,z_1,\ldots,z_n$ lie in the
upper half-plane. Applying the operator and specialization assertions of
Lemma~\ref{lem:ub_stability} shows that $F(x,u,t)$ is real-rooted as a
polynomial in $x$. Its leading coefficient is one.
Thus $F$ is hyperbolic in the $x$ direction, has degree $2d$, and satisfies
$F(1,0,0)=1$.
There are real symmetric matrices $A,T$ of order $2d$ such that
\begin{equation}\label{eqn:ub_ternary_representation}
 F(x,u,t)=\det(xI_{2d}+uA+tT).
\end{equation}
This representation follows from Lemma~\ref{lem:preli_ternary_representation} applied to $F$.
At $t=0$, we have
\[
 \det(xI_{2d}+uA)=x^{2d-2}(x+u)^2.
\]
This equality follows from Eq.~\eqref{eqn:ub_ternary_representation} and the rank-one determinant formula for $xI_d+uvv^*$.
Hence the eigenvalues of $A$ are two ones and $2d-2$ zeros; in particular,
$A$ is a rank-two orthogonal projection.
Also $P(x)=\det(xI_{2d}+T)$, so $xI_{2d}+T\succ0$ whenever $x>r$.
Differentiate Eq.~\eqref{eqn:ub_ternary_representation} in $u$ at $u=0,t=1$:
\[
 2v^*G_xv=\tr[A(xI_{2d}+T)^{-1}]>0.
\]
Since $v$ was arbitrary, $G_x\succ0$.

The entries of $G_x$ are rational functions with denominator $2P(x)$,
so they are continuous on $(r,\infty)$.

{\bf Proof of Part (c).} As $x\to+\infty$, we have
\[
 H(xI_d)=x^{2d}+O(x^{2d-2}),\qquad
 \nabla H(xI_d)=2x^{2d-1}I_d+O(x^{2d-3}).
\]
The first expansion follows from the leading term $\det(X)^2$ of $H$ and the degree bound $2d-2$ for the remaining terms. The second follows by differentiating the homogeneous terms before evaluating at $X=xI_d$.
For $d=1$, the absent lower-degree gradient terms are zero.
Dividing gives part~(\ref{lem:ub_gradient_domain_c}).

{\bf Proof of Part (d).} The chain rule gives
$P'(x)=\tr[\nabla H(xI_d)]=2P(x)\tr[G_x]$, proving part~(\ref{lem:ub_gradient_domain_d}).
\end{proof}

\subsection{The differential identity}

To derive an identity for the gradient, we first express the doubled polynomial as a finite differential operator applied to the squared determinant. We need to know how this operator acts on a polynomial multiplied by its matrix argument.

\begin{lemma}[Finite heat representation and commutation]\label{lem:ub_heat}
For positive semidefinite rank-one or zero matrices $B_i$, define
\[
 p_0(X):=\det(X)^2,\qquad
 L:=\sum_iD_{B_i}^2,\qquad
 H:=\prod_i(1-\tfrac12D_{B_i}^2)p_0.
\]
\begin{enumerate}[label=\textup{(\alph*)},ref=\alph*,nosep]
\item\label{lem:ub_heat_a} The heat representation is $H=\exp(-L/2)p_0$, where the exponential is a finite sum on each polynomial.
\item\label{lem:ub_heat_b} For every matrix-valued polynomial $F$,
\[
 \exp(-L/2)(XF)=(X-\sum_i B_iD_{B_i})\exp(-L/2)F.
\]
\end{enumerate}
\end{lemma}
\begin{proof}

{\bf Proof of Part (a).} The determinant is affine along a rank-one direction: this follows from
multilinearity in its columns, because every term using two columns of the
same rank-one perturbation vanishes. Hence $p_0(X+tB_i)$ has degree at
most two in $t$, so $D_{B_i}^4p_0=0$.
All constant-coefficient directional derivatives commute. Expanding the
product of the finite exponentials, any term containing
$D_{B_i}^4$ vanishes on $p_0$, even after other directional derivatives
have been applied. Thus
\[
 \exp(-L/2)p_0=\prod_i\exp(-D_{B_i}^2/2)p_0
             =\prod_i(1-D_{B_i}^2/2)p_0,
\]
which proves part~(\ref{lem:ub_heat_a}).

{\bf Proof of Part (b).} Let $M_X$ denote left multiplication by the matrix variable $X$, and define
$K:=\sum_i B_iD_{B_i}$, acting on matrix-valued polynomials.
We have
\[
 L(M_XF)=M_X(LF)+2KF.
\]
This identity follows from the product rule for each $D_{B_i}^2(XF)$, since $D_{B_i}X=B_i$ and $D_{B_i}^2X=0$.
Thus $[L,M_X]=2K$, while $[L,K]=0$.
Induction on $j$ now gives
$L^jM_X=M_XL^j+2jKL^{j-1}$ for $j\ge1$.
Insert this equality in the finite power series for $\exp(-L/2)$ to obtain
$\exp(-L/2)M_X=(M_X-K)\exp(-L/2)$, as required.
\end{proof}

We now apply the commutation formula to the gradient of the squared determinant. This gives an equation for the logarithmic gradient of the doubled polynomial in which the covariance map appears explicitly.

\begin{lemma}[The matrix identity and congruence]\label{lem:ub_gradient_identity}
Let $B_1,\ldots,B_n$ be positive semidefinite $d\times d$ matrices of rank at most one, and let the polynomial $H$ be defined as in Lemma~\ref{lem:ub_heat}. Let
$G(X):=\tfrac12\nabla\log H(X)$ wherever $H(X)>0$, and define
$\mathscr{V}(T):=\sum_i B_i T B_i$.
\begin{enumerate}[label=\textup{(\alph*)},ref=\alph*,nosep]
\item\label{lem:ub_gradient_identity_a} The matrix $G$ satisfies
\[
 XG-\sum_i B_iD_{B_i}G-2\mathscr{V}(G)G=I_d.
\]
\item\label{lem:ub_gradient_identity_b} If $G\succ0$ and $\kappa\in\R$, define $Q_\kappa:=G^{-1}+\kappa\mathscr{V}(G)-X$. Then
\[
 GQ_\kappa G=-\sum_i G B_iD_{B_i}G-(2-\kappa)G\mathscr{V}(G)G.
\]
The right-hand side is Hermitian and is positive semidefinite if and only if $Q_\kappa\succeq0$.
\end{enumerate}
\end{lemma}
\begin{proof}

{\bf Proof of Part (a).} For invertible Hermitian $X$, we have
\[
 \nabla p_0(X)=2\det(X)^2X^{-1},\qquad
 X\nabla p_0(X)=2p_0(X)I_d.
\]
The first equality follows by differentiating $p_0(X)=\det(X)^2$. The second follows by multiplying the first by $X$ on the left.
Both sides of the second identity are polynomial in the real coordinates of $X$, so it
holds for every Hermitian $X$.
We have
\[
 X\nabla H-\sum_i B_iD_{B_i}\nabla H=2HI_d.
\]
This identity follows by applying $\exp(-L/2)$ to $X\nabla p_0=2p_0I_d$ and using Lemma~\ref{lem:ub_heat}. The gradient commutes with the constant-coefficient differential operators.
For $H>0$, we have
\[
 XG-\sum_i B_iD_{B_i}G
       -2\sum_i\tr[B_iG]B_iG=I_d.
\]
This identity follows by substituting $\nabla H=2HG$ and $D_{B_i}H=2H\tr[B_iG]$ into the preceding identity, applying the product rule, and dividing by $2H$.
The rank-one identity $B_iGB_i=\tr[B_iG]B_i$ turns the last sum into
$2\mathscr{V}(G)G$, proving part~(\ref{lem:ub_gradient_identity_a}).

{\bf Proof of Part (b).} Multiplying the identity in part~(\ref{lem:ub_gradient_identity_a}) on the left by $G$ and rearranging
gives the identity in part~(\ref{lem:ub_gradient_identity_b}).
Its left side is Hermitian, and congruence by the invertible Hermitian
matrix $G$ preserves positive semidefiniteness.
\end{proof}

\subsection{Primitive forms and a contraction bound}

The derivative estimates will be evaluated on a cone of Hermitian matrices. We first describe this cone and establish the sign of the polarization on its closure.

\begin{lemma}[Real roots along positive definite directions]\label{lem:ub_hyp}
Let $m\ge1$, $0\le h<m$, and let $\mathscr{U}_1,\ldots,\mathscr{U}_h$ be positive semidefinite
$m\times m$ matrices such that $\mathscr{D}:=D_{\mathscr{U}_1}\cdots D_{\mathscr{U}_h}\det$ is nonzero.
Define $\nu:=m-h$. Let $\operatorname{Hyp}(\mathscr{D})$ be the connected component of
$\{\mathscr{T}_0=\mathscr{T}_0^*:\mathscr{D}(\mathscr{T}_0)>0\}$ containing $I_m$, and let $\widetilde{\mathscr{D}}$ be the symmetric
$\nu$-linear polarization of $\mathscr{D}$. For a matrix $M$, extend derivatives and gradients complex linearly, with $D_M\mathscr{D}(\mathscr{T}_0)=\tr[\nabla\mathscr{D}(\mathscr{T}_0)M]$.
\begin{enumerate}[label=\textup{(\alph*)},ref=\alph*,nosep]
\item\label{lem:ub_hyp_a} $\mathscr{D}(I_m)>0$ and $\mathscr{D}$ is hyperbolic in $I_m$. For every Hermitian $\mathscr{T}_0$ and every $E\in\operatorname{Hyp}(\mathscr{D})$, the polynomial $t\mapsto\mathscr{D}(\mathscr{T}_0+tE)$ is real-rooted.
\item\label{lem:ub_hyp_b} $\operatorname{Hyp}(\mathscr{D})$ is an open convex cone containing all positive definite matrices. Its closure contains all positive semidefinite matrices, and its boundary lies in $\{\mathscr{D}=0\}$.
\item\label{lem:ub_hyp_c} $\widetilde{\mathscr{D}}(\mathscr{T}_1,\ldots,\mathscr{T}_\nu)\ge0$ whenever all $\mathscr{T}_j\in\overline{\operatorname{Hyp}(\mathscr{D})}$.
\end{enumerate}
\end{lemma}
\begin{proof}

{\bf Proof of Part (a).} First, every nonzero mixed derivative in semipositive directions is positive at $I_m$.
To see this, expand each direction into a sum of rank-one matrices using its spectral decomposition.
For a tuple $v_1,\ldots,v_j$, the corresponding rank-one mixed derivative is zero if the vectors are dependent, because a perturbation supported on their span has total degree at most the dimension of that span in the determinant.
If they are independent, let $U$ have orthonormal columns spanning their orthogonal complement and let $S$ have columns $v_1,\ldots,v_j,U$.
Then
\[
 \det(\mathscr{T}_1+\sum_{a=1}^j t_av_av_a^*)
 =|\det S|^2\det(S^{-1}\mathscr{T}_1S^{-*}+\operatorname{diag}(t_1,\ldots,t_j,0,\ldots,0)).
\]
We have
\begin{equation}\label{eqn:ub_rank_one_coefficient}
 D_{v_1v_1^*}\cdots D_{v_jv_j^*}\det(\mathscr{T}_1)=|\det S|^2\det(U^*\mathscr{T}_1U).
\end{equation}
This equality follows by comparing the coefficients of $t_1\cdots t_j$ in the preceding identity. The remaining block is $U^*\mathscr{T}_1U$ because the bottom rows of $S^{-1}$ are $U^*$.
In particular it is positive at $\mathscr{T}_1=I_m$.
If the mixed derivative is nonzero, at least one independent tuple occurs in its expansion, proving the assertion.

Now let $p$ be homogeneous with $\deg p\geq2$, hyperbolic in $u$, with cone $C$.
For $v\in C$, define $q:=D_vp$.
Rolle's theorem applied to $p(\mathscr{T}_1+tv)$ shows that $q$ is hyperbolic in $v$, and $q(v)=(\deg p)p(v)>0$.
Polarized positivity gives
\[
 q(\mathscr{T}_0)=(\deg p)\widetilde p(v,\mathscr{T}_0,\ldots,\mathscr{T}_0)>0\qquad(\mathscr{T}_0\in C).
\]
Thus the connected set $C$ lies in the positive component of $q$ containing $v$ and $u$.
Lemma~\ref{lem:preli_garding} makes $q$ hyperbolic in $u$ as well.

Suppose instead that $v\in\overline C$ and $q(u)>0$.
For $\epsilon>0$, openness and convexity give $v+\epsilon u\in C$.
The preceding paragraph applies to $q_\epsilon:=D_{v+\epsilon u}p$, whose cone contains $C$.
Coefficientwise convergence $q_\epsilon\to q$, together with the nonzero leading coefficient $q(u)$, shows that $q(\mathscr{T}_1+tu)$ is real-rooted for every $\mathscr{T}_1$.
For $\mathscr{T}_0\in C$, choose $\delta>0$ with $\mathscr{T}_0-\delta u\in C$.
We have
\[
 q_\epsilon(\mathscr{T}_0)\geq\delta^{\deg p-1}q_\epsilon(u).
\]
This inequality follows by expanding the polarization at $\mathscr{T}_0=(\mathscr{T}_0-\delta u)+\delta u$ and retaining the term with $\deg p-1$ copies of $\delta u$. Every discarded term is nonnegative.
Taking the limit yields $q(\mathscr{T}_0)\geq\delta^{\deg p-1}q(u)>0$.
Hence the cone of $q$ containing $u$ also contains $C$.

The determinant is hyperbolic in $I_m$ with the positive definite cone.
Every partial derivative $D_{\mathscr{U}_1}\cdots D_{\mathscr{U}_j}\det$ is nonzero, since otherwise $\mathscr{D}$ would be zero.
Its value at $I_m$ is positive by Eq.~\eqref{eqn:ub_rank_one_coefficient} applied to the independent tuples in its rank-one expansion.
Apply the closed-cone directional-derivative argument successively: each current cone contains the positive definite cone, so its closure contains the next $\mathscr{U}_j\succeq0$, and the required positive derivative value at $I_m$ has just been established.
This proves hyperbolicity of $\mathscr{D}$ and inclusion of the positive definite cone in $\operatorname{Hyp}(\mathscr{D})$.
Lemma~\ref{lem:preli_garding}(\ref{lem:preli_garding_b}) gives hyperbolicity in every direction $E\in\operatorname{Hyp}(\mathscr{D})$.

{\bf Proof of Part (b).} By Lemma~\ref{lem:preli_garding}(\ref{lem:preli_garding_a}), $\operatorname{Hyp}(\mathscr{D})$ is an open convex cone. It contains every positive definite matrix by the preceding argument, so its closure contains every positive semidefinite matrix. A boundary point with $\mathscr{D}>0$ would have a neighbourhood contained in $\{\mathscr{D}>0\}$ meeting $\operatorname{Hyp}(\mathscr{D})$ and hence belong to the same component, a contradiction.

{\bf Proof of Part (c).} Lemma~\ref{lem:preli_garding}(\ref{lem:preli_garding_c}) applied to $\mathscr{D}$ gives nonnegativity of its polarization on the closed cone.
\end{proof}

Riemann~\cite{rie57} proved that the normalized period matrix of a compact Riemann surface is symmetric and has positive definite imaginary part.
Hodge~\cite{hod35} generalized these bilinear relations from holomorphic one-forms on curves to primitive cohomology classes on smooth complex projective varieties.
In Lemma~\ref{lem:ub_li}, we prove the corresponding sign inequality for primitive $(2,1)$-forms when a power of a single positive definite $(1,1)$-form is replaced by a product that can include distinct positive semidefinite factors.

\begin{lemma}[A sign inequality for primitive forms]\label{lem:ub_li}
Let $m,h,\mathscr{U}_1,\ldots,\mathscr{U}_h$ and $\mathscr{D}$ be as in Lemma~\ref{lem:ub_hyp}, with $\nu:=m-h\geq3$. Let $e^1,\ldots,e^m$ be the basis dual to an orthonormal basis $f_1,\ldots,f_m$ of $\C^m$. Define
$\mathscr{A}(B):=i\sum_{a,b}B_{ab} e^a\wedge\overline{e^b}$.
For a top-degree form $\eta$, let $\operatorname{dens}(\eta)$ denote its coefficient against
$\prod_{a=1}^m i e^a\wedge\overline{e^a}$.
Products of forms denote exterior products.
For each complex subspace $\mathscr{E}\subseteq\C^m$, let $\mathscr{F}^{j,\ell}(\mathscr{E})$ denote the space of constant $(j,\ell)$-forms on $\mathscr{E}$. Define $\mathscr{F}^{j,\ell}:=\mathscr{F}^{j,\ell}(\C^m)$. Let $\mathscr{T}_0\in\operatorname{Hyp}(\mathscr{D})$ and define
\[
\mathscr{P}:=\prod_{j=1}^h\mathscr{A}(\mathscr{U}_j),\qquad \mathscr{L}:=\mathscr{P}\mathscr{A}(\mathscr{T}_0)^{\nu-3}.
\]
Then every $\psi\in\mathscr{F}^{2,1}$ with $\psi\mathscr{L}\mathscr{A}(\mathscr{T}_0)=0$ satisfies $\operatorname{dens}(i\psi\bar\psi\mathscr{L})\leq0$.
\end{lemma}
\begin{proof}
Let $x:=\mathscr{A}(\mathscr{T}_0)$ and define the Hermitian form
$\mathscr{S}(\varphi_1,\varphi_2):=-\operatorname{dens}(i\varphi_1\overline{\varphi_2}\mathscr{L})$ on $\mathscr{F}^{2,1}$.
Define $\mathscr{K}_{\mathscr{P}}:=\{a\in\mathscr{F}^{1,0}:\mathscr{P} a=0\}$ and $r:=m-\dim \mathscr{K}_{\mathscr{P}}$.
Lemma~\ref{lem:ub_hr_boundary_index} proves that $\mathscr{S}$ has at most $r$ negative eigenvalues.
Lemma~\ref{lem:ub_hr_pure} proves that
\[
 J(a,b):=\operatorname{dens}(ia\bar b\mathscr{P} x^{\nu-1})
\]
is positive semidefinite with kernel $\mathscr{K}_{\mathscr{P}}$.
Choose a linear complement $E$ of $\mathscr{K}_{\mathscr{P}}$ in $\mathscr{F}^{1,0}$.
Since $\mathscr{S}(xa,xb)=-J(a,b)$, multiplication by $x$ is injective on $E$ and $xE$ is an $r$-dimensional negative definite subspace for $\mathscr{S}$.
The hypothesis $\psi\mathscr{L} x=0$ gives
$\mathscr{S}(\psi,xa)=0$ for every $a\in E$.
If $\mathscr{S}(\psi,\psi)<0$, the orthogonal sum of $xE$ and the line spanned by $\psi$ would have dimension $r+1$ and be negative definite, a contradiction.
Therefore $\mathscr{S}(\psi,\psi)\geq0$, which is the desired inequality.
\end{proof}

The proof of the primitive sign inequality uses a pairing on forms of bidegree $(1,0)$. To count its nonzero directions, we determine which forms are annihilated by multiplication by the product of the semipositive factors.

\begin{lemma}[Strong positivity and kernels of Hermitian pairings]\label{lem:ub_hr_pure}
Let $m,h,\mathscr{U}_1,\ldots,\mathscr{U}_h$ and $\mathscr{D}$ be as in Lemma~\ref{lem:ub_hyp}, with $\nu:=m-h\geq1$. Let $\mathscr{T}_0\in\operatorname{Hyp}(\mathscr{D})$.
Let $\mathscr{A}$, $\operatorname{dens}$, and $\mathscr{P}$ be defined as in Lemma~\ref{lem:ub_li}. Define $x:=\mathscr{A}(\mathscr{T}_0)$ and $\mathscr{I}:=\mathscr{A}(I_m)$.
A real $(a,a)$-form is called strongly positive if it is a finite sum, with nonnegative coefficients, of products
$\pi(v_1)\cdots\pi(v_a)$, where $\pi(v):=iv\wedge\bar v$ and $v$ is a $(1,0)$-form.
\begin{enumerate}[label=\textup{(\alph*)},ref=\alph*,nosep]
\item\label{lem:ub_hr_pure_a} For $0\leq s\leq\nu$, the form $\mathscr{P}x^s$ is strongly positive.
\item\label{lem:ub_hr_pure_b} For $0\leq j\leq\nu$, the Hermitian form
\[
 J_j(a,b):=i^{j^2}\operatorname{dens}(a\bar b\mathscr{P}x^{\nu-j}),\qquad a,b\in\mathscr{F}^{j,0},
\]
is positive semidefinite and has kernel $\{a:\mathscr{P}a=0\}$.
\item\label{lem:ub_hr_pure_c} If $h\geq1$ and $\mathscr{U}_2,\ldots,\mathscr{U}_h$ are positive definite, then for each $0\leq j\leq\nu$ the kernel of $J_j$ is $\{a\in\mathscr{F}^{j,0}:\mathscr{A}(\mathscr{U}_1)a=0\}$.
\item\label{lem:ub_hr_pure_d} Suppose $h\geq1$, the factors $\mathscr{U}_2,\ldots,\mathscr{U}_h$ are positive definite, and $\mathscr{B}:=\mathscr{A}(\mathscr{U}_1)$ has rank $\kappa\geq2$. Let $P:=\prod_{j=2}^h\mathscr{A}(\mathscr{U}_j)$. There are a coframe $w_1,\ldots,w_m$ with $\mathscr{B}=\sum_{j=1}^{\kappa}\pi(w_j)$ and a scalar $a\in\R$ such that the following holds. Define
\[
 \mathscr{X}:=i(w_1\overline{w_2}+w_2\overline{w_1}),\qquad \mathscr{B}_\tau:=\mathscr{B}+\tau\mathscr{X},\qquad x_\tau:=x+\tau a\pi(w_1).
\]
For $-1\leq \tau\leq1$, $\mathscr{B}_\tau$ is semipositive and $x_\tau$ belongs to the hyperbolicity cone of $y\mapsto\operatorname{dens}(P\mathscr{B}_\tau y^\nu)$ containing $\mathscr{I}$. Both endpoint forms $\mathscr{B}_{\pm1}$ have rank $\kappa-1$, and $P\mathscr{B}_\tau x_\tau^s$ is affine in $\tau$ for every integer $0\leq s\leq\nu$.
\end{enumerate}
\end{lemma}
\begin{proof}

{\bf Proof of Part (a).} 

Differentiating $\det(\mathscr{T}_1)=\operatorname{dens}(\mathscr{A}(\mathscr{T}_1)^m)/m!$ gives $\mathscr{D}(\mathscr{T}_1)=\operatorname{dens}(\mathscr{P}\mathscr{A}(\mathscr{T}_1)^\nu)/\nu!$.
We first derive two consequences of Lemma~\ref{lem:ub_hyp}.
If $B_{\mathrm{dir}}\succeq0$ and $D_{B_{\mathrm{dir}}}\mathscr{D}\ne0$, then $D_{B_{\mathrm{dir}}}\mathscr{D}(\mathscr{T}_1)>0$ throughout $\operatorname{Hyp}(\mathscr{D})$.
Indeed, choose $\delta>0$ with $\mathscr{T}_1-\delta I_m\in\operatorname{Hyp}(\mathscr{D})$ and expand the polarization of $D_{B_{\mathrm{dir}}}\mathscr{D}(\mathscr{T}_1)$ at $\mathscr{T}_1=(\mathscr{T}_1-\delta I_m)+\delta I_m$.
All terms are nonnegative, and the term with $\nu-1$ copies of $\delta I_m$ is positive because $D_{B_{\mathrm{dir}}}\mathscr{D}(I_m)>0$, as follows by expanding the semipositive directions into rank-one matrices.
If $\nu\geq2$ and $B_{\mathrm{dir}}$ has rank one, restriction to its kernel identifies $D_{B_{\mathrm{dir}}}\mathscr{D}$, up to a positive constant, with the mixed determinant for the restricted $\mathscr{U}_j$.
Consequently, whenever this restriction is nonzero, $\mathscr{T}_1|_{\ker B_{\mathrm{dir}}}$ belongs to its cone: restrict a path from $I_m$ to $\mathscr{T}_1$ inside $\operatorname{Hyp}(\mathscr{D})$ and use the strict positivity just proved.

We next prove strong positivity when $h=0$, or when $h\geq1$ and all factors except the first are positive definite.
For $h=0$, $\mathscr{T}_0$ is positive definite and the assertion follows by diagonalizing $\mathscr{T}_0$.
Otherwise define $\mathscr{B}:=\mathscr{A}(\mathscr{U}_1)$ and $P:=\prod_{j=2}^h\mathscr{A}(\mathscr{U}_j)$.
We induct on $m$, and within each dimension on $\rank\mathscr{B}$.
If $\mathscr{B}$ has rank one, choose $w_1$ with $\mathscr{B}=\pi(w_1)$. Restriction to $\mathscr{E}:=\ker w_1$ gives the same problem in dimension $m-1$, with prefix $P|_{\mathscr{E}}$ and $x|_{\mathscr{E}}$ in its cone.
The equality $\mathscr{B}Px^s=\pi(w_1)(P|_{\mathscr{E}})(x|_{\mathscr{E}})^s$ proves the claim by induction.
Positive scalar multiples of $\pi(w_1)$ cause no change.

Suppose that $\mathscr{B}$ has rank $\kappa\geq2$.
Choose a complex coframe $w_1,\ldots,w_m$ with
\[
 \mathscr{B}=\pi(w_1)+\pi(w_2)+\mathscr{B}_{\mathrm{rem}},\qquad
 \mathscr{X}:=i(w_1\overline{w_2}+w_2\overline{w_1}).
\]
Here $\mathscr{B}_{\mathrm{rem}}:=\mathscr{B}-\pi(w_1)-\pi(w_2)$ is a sum of $\kappa-2$ coordinate rank-one forms.
Changing coframe multiplies all top-degree coefficients by a positive constant and does not affect positivity.
We have $\pi(w_1)^2=\mathscr{X}\pi(w_1)=0$, and $\mathscr{B}_\tau:=\mathscr{B}+\tau\mathscr{X}$ is semipositive for $-1\leq \tau\leq1$, with rank $\kappa-1$ at both endpoints.
The product $P\mathscr{B}\pi(w_1)$ is nonzero, because $\mathscr{B}\pi(w_1)\ne0$ and the factors of $P$ are positive definite.
The first paragraph therefore gives $\operatorname{dens}(P\mathscr{B}\pi(w_1)x^{\nu-1})>0$.
Define
\[
 a:=-\frac{\operatorname{dens}(P\mathscr{X}x^\nu)}{\nu\operatorname{dens}(P\mathscr{B}\pi(w_1)x^{\nu-1})},\qquad x_\tau:=x+\tau a\pi(w_1).
\]
Expansion using $\pi(w_1)^2=\mathscr{X}\pi(w_1)=0$ shows that
\begin{equation}\label{eqn:ub_hr_pencil}
 \operatorname{dens}(P\mathscr{B}_\tau x_\tau^\nu)=\operatorname{dens}(P\mathscr{B}x^\nu)>0,\qquad
 P\mathscr{B}_\tau x_\tau^s=P\mathscr{B}x^s+\tau(P\mathscr{X}x^s+saP\mathscr{B}\pi(w_1)x^{s-1}).
\end{equation}
For $s=0$ the last summand is interpreted as zero.
For each $\tau$, the polynomial $\zeta\mapsto\operatorname{dens}(P\mathscr{B}_\tau(x_\tau+\zeta\mathscr{I})^\nu)$ has only real roots and positive leading coefficient, by Lemma~\ref{lem:ub_hyp}.
All its roots are negative at $\tau=0$.
They remain negative on $[-1,1]$, since they vary continuously and its constant term never vanishes.
Thus $x_\tau$ lies in the cone for $P\mathscr{B}_\tau$: the path $x_\tau+\zeta\mathscr{I}$, $\zeta\geq0$, has positive polynomial value and reaches a positive definite form.
The induction hypothesis applies at $\tau=\pm1$.
The affine identity in Eq.~\eqref{eqn:ub_hr_pencil} expresses $P\mathscr{B}x^s$ as the average of these two strongly positive endpoint products.
This completes the induction.

For arbitrary semipositive $\mathscr{U}_j$, replace each by $\mathscr{U}_j+\epsilon I_m$.
For sufficiently small $\epsilon>0$, $\mathscr{T}_0$ remains in the corresponding cone: the polynomial is positive on the compact line segment from $I_m$ to $\mathscr{T}_0$, and stays positive there under a sufficiently small coefficient perturbation.
The result just proved applies to the perturbed product, and passage to the limit proves strong positivity.
The cone of strongly positive forms is closed: its nonzero generators, normalized to have coefficient one after multiplication by $\mathscr{I}^{m-a}$, form a compact set parametrized by complex $a$-planes; their convex hull is compact, and this normalization bounds the total coefficient of any convergent sum.

{\bf Proof of Part (b).} First take $x=\mathscr{I}$.
Decompose $\mathscr{P}$ into strongly positive rank-one products $G$.
For each nonzero summand, $i^{j^2}\operatorname{dens}(a\bar aG\mathscr{I}^{\nu-j})$ is a positive multiple of the squared Euclidean norm of the restriction of $a$ to the complementary $\nu$-plane.
This follows by choosing an orthonormal basis on that plane and expanding $a$ in its exterior basis.
It vanishes exactly when $Ga=0$.
Thus the sum is nonnegative, and it vanishes exactly when $\mathscr{P} a=0$: vanishing of the sum kills every $Ga$, while $\mathscr{P} a=0$ directly makes the sum zero.

Choose $\delta>0$ with $x-\delta\mathscr{I}$ in the cone.
The form
\[
 \mathscr{P} x^{\nu-j}-\delta^{\nu-j}\mathscr{P}\mathscr{I}^{\nu-j}
\]
is strongly positive. This follows by expanding $x^{\nu-j}=((x-\delta\mathscr{I})+\delta\mathscr{I})^{\nu-j}$. After the pure $\delta\mathscr{I}$ term is subtracted, each remaining term is strongly positive by part~(\ref{lem:ub_hr_pure_a}) applied at $x-\delta\mathscr{I}$ and multiplication by powers of $\mathscr{I}$.
Its pairing on pure forms is nonnegative by the same exterior-basis computation.
Hence $J_j$ has exactly the kernel just identified.

{\bf Proof of Part (c).} By hypothesis the factors of $P$ are positive definite, so their spectral lower bounds give $P-c\mathscr{I}^{h-1}$ strongly positive for some $c>0$.
The same comparison bounds $J_j$ below by a positive multiple of the pure pairing for $\mathscr{B}\mathscr{I}^{m-1-j}$, whose kernel is $\{a:\mathscr{B}a=0\}$.
The reverse kernel inclusion follows from $\mathscr{B}$ being a factor of $\mathscr{P}$.

{\bf Proof of Part (d).} Choose the coframe and $a$ as in the proof of part~(\ref{lem:ub_hr_pure_a}). In this coframe the block of $\mathscr{B}_\tau$ indexed by $w_1,w_2$ has eigenvalues $1+\tau$ and $1-\tau$, and the other $\kappa-2$ nonzero diagonal entries equal one. This gives semipositivity and the endpoint ranks. Eq.~\eqref{eqn:ub_hr_pencil} gives the affine dependence. The path $x_\tau+\zeta\mathscr{I}$, $\zeta\geq0$, from part~(\ref{lem:ub_hr_pure_a}) places $x_\tau$ in the stated cone.
\end{proof}

We next count the negative directions of two Hermitian forms that arise in the index argument. The case of a single negative direction also gives a sign condition for the inverse form on a subspace of functionals.

\begin{lemma}[Elementary signature computations]\label{lem:ub_hr_signatures}
For a Hermitian form $\mathscr{S}$, let $\operatorname{ind}_{-}(\mathscr{S})$ be the dimension of a maximal negative definite subspace.
\begin{enumerate}[label=\textup{(\alph*)},ref=\alph*,nosep]
\item\label{lem:ub_hr_signatures_a} If $m\geq3$, $\mathscr{T}_0\succ0$, and $x:=\mathscr{A}(\mathscr{T}_0)$, the form
$\mathscr{S}(\varphi_1,\varphi_2):=-\operatorname{dens}(i\varphi_1\overline{\varphi_2} x^{m-3})$ on $\mathscr{F}^{2,1}$ has $\operatorname{ind}_{-}(\mathscr{S})=m$.
\item\label{lem:ub_hr_signatures_b} If $\mathscr{P}$ is a nonzero product of semipositive forms, $\nu:=m-h\geq2$, and $x$ is in its mixed determinant cone, then
$B(\varphi_1,\varphi_2):=-\operatorname{dens}(\varphi_1\overline{\varphi_2}\mathscr{P} x^{\nu-2})$ on $\mathscr{F}^{1,1}$ has $\operatorname{ind}_{-}(B)=1$.
\item\label{lem:ub_hr_signatures_c} If $B$ is nondegenerate with $\operatorname{ind}_{-}(B)=1$ and $w\ne0$ satisfies $B(w,w)\leq0$, the inverse Hermitian form $B^{-1}$ is nonnegative on the functionals that vanish on $w$.
\end{enumerate}
\end{lemma}
\begin{proof}

{\bf Proof of Part (a).} Since $\mathscr{T}_0$ is positive definite, a change of coframe reduces to $x=\mathscr{I}$.
Let $\psi:=\sum_{a<b,c}g_{ab\bar c} e^a e^b \overline{e^c}$, extend $g$ antisymmetrically in $a,b$, and define $c_a:=\sum_b g_{ab\bar b}$.
We have
\begin{equation}\label{eqn:ub_hr_classical}
 \frac{\mathscr{S}(\psi,\psi)}{(m-3)!}
 =\sum_{a<b,c}|g_{ab\bar c}|^2-\sum_a|c_a|^2.
\end{equation}
In the exterior-basis expansion, a monomial with $c\notin\{a,b\}$ contributes its squared modulus. The remaining nonzero pairings are between $g_{ab\bar b}$ and $g_{ad\bar d}$ with $b\ne d$, and have the negative sign appearing on the right.
Let $L a:=\mathscr{I} a$ on $\mathscr{F}^{1,0}$, with the exterior bases orthonormal.
The coefficient formula gives $L^*\psi=-i\sum_a c_a e^a$ and $L^*L=(m-1)I$.
Consequently $\mathscr{F}^{2,1}=\ker L^*\mathbin{\perp}\operatorname{ran}L$.
Eq.~\eqref{eqn:ub_hr_classical} is positive definite on $\ker L^*$ and equals
$-(m-3)!(m-1)(m-2)\|a\|^2$ on $La$.
The two summands are also $\mathscr{S}$-orthogonal, proving the asserted index.

{\bf Proof of Part (b).} Define $F:=\mathscr{P} x^{\nu-2}$.
For every real $(1,1)$-form $\vartheta$, we have
\[
 \operatorname{dens}(F\vartheta x)^2\geq\operatorname{dens}(F\vartheta^2)\operatorname{dens}(Fx^2).
\]
This inequality follows from the nonnegative discriminant of $t\mapsto\operatorname{dens}(F(\vartheta+tx)^2)$, whose leading coefficient is $\operatorname{dens}(Fx^2)>0$. The quadratic is a positive multiple of the $(\nu-2)$nd derivative of $\operatorname{dens}(\mathscr{P}(\vartheta+tx)^\nu)$, so its roots are real by Lemma~\ref{lem:ub_hyp} and Rolle's theorem.
Therefore $-\operatorname{dens}(F\vartheta^2)\geq0$ on the real hyperplane $\operatorname{dens}(F\vartheta x)=0$, whereas $-\operatorname{dens}(Fx^2)<0$.
There is exactly one negative direction.
Every complex $(1,1)$-form is $\vartheta+iC$ with $\vartheta,C$ real, and
$B(\vartheta+iC,\vartheta+iC)=-\operatorname{dens}(F(\vartheta^2+C^2))$.
Thus complexification preserves this negative index.

{\bf Proof of Part (c).} Identify linear functionals with vectors by $B$; the functionals vanishing on $w$ correspond to $w^{\perp_B}$, and their inverse pairing is $B$ on that subspace.
If $B(w,w)<0$, a negative direction in $w^{\perp_B}$ would give two orthogonal negative directions.
If $B(w,w)=0$, nondegeneracy supplies $v$ with $B(w,v)=1$.
Replacing $v$ by $v-B(v,v)w/2$ makes $B(v,v)=0$.
The plane spanned by $w,v$ has one positive and one negative eigenvalue, so its orthogonal complement is positive definite.
Its direct sum with the line spanned by $w$ is $w^{\perp_B}$, proving nonnegativity.
\end{proof}

We first bound the negative index when only the first factor can be singular. Its rank determines the bound, with one fewer possible negative direction in the rank-one case.

\begin{lemma}[Index with one possibly singular factor]\label{lem:ub_hr_interior_index}
In the setting of Lemma~\ref{lem:ub_li}, suppose $h\geq1$ and $\mathscr{U}_2,\ldots,\mathscr{U}_h$ are positive definite.
Define $\mathscr{B}:=\mathscr{A}(\mathscr{U}_1)$, $\kappa_0:=\rank\mathscr{U}_1$, $x:=\mathscr{A}(\mathscr{T}_0)$ and
$\mathscr{S}(\varphi_1,\varphi_2):=-\operatorname{dens}(i\varphi_1\overline{\varphi_2}\mathscr{P} x^{\nu-3})$ on $\mathscr{F}^{2,1}$.
Then
\[
 \operatorname{ind}_{-}(\mathscr{S})\leq R_m(\kappa_0),\qquad
 R_m(1):=m-1,\quad R_m(\kappa_0):=m\quad(\kappa_0\geq2).
\]
Equivalently, the bound is $m-\dim\{a\in\mathscr{F}^{1,0}:\mathscr{B}a=0\}$.
\end{lemma}
\begin{proof}
We induct on $m$, and within a fixed dimension on $\kappa_0$.
When the prefix is empty, use Lemma~\ref{lem:ub_hr_signatures}(\ref{lem:ub_hr_signatures_a}).
If $\kappa_0=1$, choose $w_1$ so that $\mathscr{B}=\pi(w_1)$, and restrict to $\mathscr{E}:=\ker w_1$.
The pairing is a positive multiple of the corresponding pairing on $\mathscr{E}$, with a zero summand consisting of forms restricting to zero.
The restricted prefix factors are positive definite.
The rank-one argument of Lemma~\ref{lem:ub_hr_pure} places $x|_{\mathscr{E}}$ in their cone.
Induction in dimension, or the no-prefix case, bounds the index by $m-1$.

For $\kappa_0\geq2$, use $\mathscr{B}_\tau,x_\tau,\mathscr{X},w_1,w_2,a$ from Lemma~\ref{lem:ub_hr_pure}(\ref{lem:ub_hr_pure_d}), and define $P:=\prod_{j=2}^h\mathscr{A}(\mathscr{U}_j)$ and $\mathscr{L}_\tau:=P\mathscr{B}_\tau x_\tau^{\nu-3}$.
Thus $\mathscr{L}_\tau$ is affine in $\tau$, $x_\tau$ is admissible, and the endpoint ranks of $\mathscr{B}_\tau$ are $\kappa_0-1$.
On $\mathscr{E}:=\ker w_1$, define
\[
 \mathscr{Y}:=(Px^{\nu-3})|_{\mathscr{E}},\qquad \mathscr{Z}:=(\mathscr{B}|_{\mathscr{E}})\mathscr{Y}=\mathscr{L}_\tau|_{\mathscr{E}}.
\]
The restricted prefix has remaining degree $\nu-1\geq2$, and $x|_{\mathscr{E}}$ belongs to its cone by the first paragraph of Lemma~\ref{lem:ub_hr_pure}.
Let $n:=\dim \mathscr{E}=m-1$ and $r_0:=\rank(\mathscr{B}|_{\mathscr{E}})=\kappa_0-1$.
The form $\mathscr{Z}$ has bidegree $(n-2,n-2)$.
Lemma~\ref{lem:ub_hr_pure} implies that multiplication by $\mathscr{Z}$ on $\mathscr{F}^{1,0}(\mathscr{E})$ has kernel $\{b:(\mathscr{B}|_{\mathscr{E}})b=0\}$: apply its pure-pairing assertion after adjoining one positive definite factor, or pair $\mathscr{Z}$ with $\mathscr{I}|_{\mathscr{E}}$.
Consequently its rank is
\begin{equation}\label{eqn:ub_hyperbolic_plane_count}
 m_{\mathrm{hyp}}:=\begin{cases}m-2,&r_0=1,\\m-1,&r_0\geq2.\end{cases}
\end{equation}
Here a rank-one form kills exactly its defining one-dimensional space of $(1,0)$-forms, while a semipositive form of rank at least two kills none, as is seen by diagonalizing it.

Decompose $\mathscr{F}^{2,1}$ according to the presence of $w_1$ and $\overline{w_1}$:
\[
 \mathscr{F}^{2,1}(\mathscr{E})\ \oplus\ w_1\mathscr{F}^{1,1}(\mathscr{E})\ \oplus\ \overline{w_1}\mathscr{F}^{2,0}(\mathscr{E})\ \oplus\ \pi(w_1)\mathscr{F}^{1,0}(\mathscr{E}).
\]
The last summand is isotropic and pairs only with the first, with rank $m_{\mathrm{hyp}}$.
Its kernel is radical for every $\tau$ because $\pi(w_1)\mathscr{L}_\tau=\pi(w_1)\mathscr{Z}$.
Remove this kernel and split off the resulting $m_{\mathrm{hyp}}$ hyperbolic planes.
Their matrix has the form $\begin{pmatrix}\ast&P_0\\P_0^*&0\end{pmatrix}$, where $\ast$ denotes an arbitrary Hermitian block and $P_0$ is invertible. The inverse of this matrix has zero upper-left block.
All remaining vectors pair trivially with the isotropic last summand, so this elimination makes no correction to their pairings.
On
$\mathscr{N}\oplus w_1\mathscr{F}^{1,1}(\mathscr{E})\oplus\overline{w_1}\mathscr{F}^{2,0}(\mathscr{E})$, where $\mathscr{N}:=\{\varphi_1\in\mathscr{F}^{2,1}(\mathscr{E}):\mathscr{Z}\varphi_1=0\}$, the remaining matrix is
\begin{equation}\label{eqn:ub_hr_blocks}
 \begin{pmatrix}\mathscr{M}_{00}(\tau)&\mathscr{M}_{01}(\tau)&\mathscr{M}_{02}(\tau)\\\mathscr{M}_{01}(\tau)^*&\mathscr{J}_1&0\\\mathscr{M}_{02}(\tau)^*&0&\mathscr{J}_2\end{pmatrix},\qquad
 \begin{aligned}
 \mathscr{J}_1(\varphi_1,\varphi_2)&:=-\operatorname{dens}(\mathscr{Z}\varphi_1\overline{\varphi_2}),\\
 \mathscr{J}_2(\eta,\eta')&:=\operatorname{dens}(\mathscr{Z}\eta\bar\eta').
 \end{aligned}
\end{equation}
The brackets here are taken in $\mathscr{E}$ with a compatible positive volume form.
Each block $\mathscr{M}_{0j}(\tau)$ is affine in $\tau$ for $j=0,1,2$.
The signs of $\mathscr{J}_1,\mathscr{J}_2$ follow by moving $w_1,\overline{w_1}$ next to each other in $-\operatorname{dens}(i\varphi_1\overline{\varphi_2}\mathscr{L}_\tau)$; the cross block between them is zero because it repeats $w_1$ or $\overline{w_1}$.
Lemma~\ref{lem:ub_hr_signatures}(\ref{lem:ub_hr_signatures_b}) gives $\operatorname{ind}_{-}(\mathscr{J}_1)=1$, and Lemma~\ref{lem:ub_hr_pure} gives $\mathscr{J}_2\succeq0$.
Thus the hyperbolic planes and these two blocks already supply
\[
 m_{\mathrm{hyp}}+1=R_m(\kappa_0-1)
\]
negative directions, where the equality follows from Eq.~\eqref{eqn:ub_hyperbolic_plane_count}.

At $\tau=\pm1$, rank induction bounds the total negative index by this same number.
It follows that $\mathscr{N}$ pairs trivially with $\ker\mathscr{J}_1$ and $\ker\mathscr{J}_2$ at both endpoints.
Otherwise, after eliminating the nondegenerate parts of $\mathscr{J}_1,\mathscr{J}_2$, a nonzero pairing with a radical vector gives a matrix $\begin{pmatrix}d&b\\\bar b&0\end{pmatrix}$ with $b\ne0$, supplying an additional negative direction.
Affineness makes these radical pairings zero for every $\tau$.
Pass to the quotients by $\ker\mathscr{J}_1$ and $\ker\mathscr{J}_2$ and take the Schur complement of the block matrix in Eq.~\eqref{eqn:ub_hr_blocks}
\[
 \mathscr{R}(\tau):=\mathscr{M}_{00}(\tau)-\mathscr{M}_{01}(\tau)\mathscr{J}_1^{-1}\mathscr{M}_{01}(\tau)^*-\mathscr{M}_{02}(\tau)\mathscr{J}_2^{-1}\mathscr{M}_{02}(\tau)^*.
\]
The endpoint bounds give $\mathscr{R}(-1),\mathscr{R}(1)\succeq0$.
Let dots denote the coefficients of $\tau$.
We have
\begin{equation}\label{eqn:ub_hr_schur}
 \mathscr{R}(0)=\frac{\mathscr{R}(-1)+\mathscr{R}(1)}{2}+\dot{\mathscr{M}}_{01} \mathscr{J}_1^{-1}\dot{\mathscr{M}}_{01}^*+\dot{\mathscr{M}}_{02} \mathscr{J}_2^{-1}\dot{\mathscr{M}}_{02}^*.
\end{equation}
This identity follows by expanding the affine blocks in $\mathscr{R}(-1)$ and $\mathscr{R}(1)$ and averaging. The terms linear in $\tau$ cancel.
Since $\mathscr{J}_2^{-1}$ is positive definite and $\mathscr{J}_1^{-1}$ has one negative eigenvalue, the last two terms together have at most one negative eigenvalue.
This proves the required bound when $\kappa_0=2$.

Suppose $\kappa_0\geq3$, so $r_0\geq2$.
For $\varphi_1\in\mathscr{N}$, the functional $\dot{\mathscr{M}}_{01}^*\varphi_1$ vanishes on $\mathscr{B}|_{\mathscr{E}}$.
To verify this, the terms containing $\pi(w_1)$ in the coefficient of $\tau$ in $\mathscr{L}_\tau$ give zero when paired with $w_1\varphi_2$.
The only remaining contribution comes from $\mathscr{X}\mathscr{Y}$ and is, up to a fixed nonzero scalar,
$\varphi_2\mapsto\operatorname{dens}(\mathscr{Y}\overline{w_2}\varphi_1\overline{\varphi_2})$ on $\mathscr{E}$.
At $\varphi_2=\mathscr{B}|_{\mathscr{E}}$ this is zero because $\mathscr{Z}\varphi_1=0$.
Moreover $\mathscr{J}_1(\mathscr{B}|_{\mathscr{E}},\mathscr{B}|_{\mathscr{E}})=-\operatorname{dens}(\mathscr{Z}(\mathscr{B}|_{\mathscr{E}})^2)\leq0$, since $\mathscr{Z}$ is strongly positive and $\mathscr{B}|_{\mathscr{E}}\succeq0$.
The class of $\mathscr{B}|_{\mathscr{E}}$ modulo $\ker\mathscr{J}_1$ is nonzero.
Indeed, the positivity comparison in Lemma~\ref{lem:ub_hr_pure} gives
$\mathscr{Z}-c(\mathscr{B}|_{\mathscr{E}})(\mathscr{I}|_{\mathscr{E}})^{n-3}$ strongly positive for some $c>0$.
As $r_0\geq2$, this implies $\operatorname{dens}(\mathscr{Z}(\mathscr{B}|_{\mathscr{E}})(\mathscr{I}|_{\mathscr{E}}))>0$, and hence $\mathscr{J}_1(\mathscr{B}|_{\mathscr{E}},\mathscr{I}|_{\mathscr{E}})\ne0$.
Lemma~\ref{lem:ub_hr_signatures}(\ref{lem:ub_hr_signatures_c}) now gives $\dot{\mathscr{M}}_{01} \mathscr{J}_1^{-1}\dot{\mathscr{M}}_{01}^*\succeq0$.
Eq.~\eqref{eqn:ub_hr_schur} shows $\mathscr{R}(0)\succeq0$.
The total negative index is therefore at most $m_{\mathrm{hyp}}+1=m=R_m(\kappa_0)$, completing the induction.
\end{proof}

\begin{lemma}[Index for singular mixed factors]\label{lem:ub_hr_boundary_index}
Let $m,h,\mathscr{U}_1,\ldots,\mathscr{U}_h$ and $\mathscr{D}$ be as in Lemma~\ref{lem:ub_hyp}, with $\nu:=m-h\geq3$. Let $\mathscr{T}_0\in\operatorname{Hyp}(\mathscr{D})$. Let $\mathscr{A}$, $\operatorname{dens}$, and $\mathscr{P}$ be defined as in Lemma~\ref{lem:ub_li}. Define $x:=\mathscr{A}(\mathscr{T}_0)$,
$\mathscr{K}_{\mathscr{P}}:=\{a\in\mathscr{F}^{1,0}:\mathscr{P} a=0\}$ and
$\mathscr{S}(\varphi_1,\varphi_2):=-\operatorname{dens}(i\varphi_1\overline{\varphi_2}\mathscr{P} x^{\nu-3})$.
Then $\operatorname{ind}_{-}(\mathscr{S})\leq m-\dim \mathscr{K}_{\mathscr{P}}$.
\end{lemma}
\begin{proof}
For $h=0$ this is Lemma~\ref{lem:ub_hr_signatures}(\ref{lem:ub_hr_signatures_a}).
For $h\geq1$, retain $\mathscr{U}_1$ as the first factor and induct on the number of singular matrices among $\mathscr{U}_2,\ldots,\mathscr{U}_h$.
The case when this number is zero is Lemma~\ref{lem:ub_hr_interior_index}; the equality of its bound with the present one follows from Lemma~\ref{lem:ub_hr_pure}.

Otherwise, reorder the remaining factors so that a singular factor is last, and define $\mathscr{P}_0:=\prod_{j=1}^{h-1}\mathscr{A}(\mathscr{U}_j)$ and $\mathscr{B}_h:=\mathscr{A}(\mathscr{U}_h)$. Then $\mathscr{P}=\mathscr{P}_0\mathscr{B}_h$, with $\mathscr{B}_h$ semipositive.
Define
\[
 \mathscr{P}_\epsilon:=\mathscr{P}_0(\mathscr{B}_h+\epsilon\mathscr{I}),\qquad
 \mathscr{S}_\epsilon(\varphi_1,\varphi_2):=-\operatorname{dens}(i\varphi_1\overline{\varphi_2}\mathscr{P}_\epsilon x^{\nu-3}),\qquad
 \mathscr{K}_{\mathscr{P}_0}:=\{a:\mathscr{P}_0a=0\}.
\]
For all sufficiently small $\epsilon>0$, $x$ lies in the perturbed cone, by the compact-path argument in Lemma~\ref{lem:ub_hr_pure}.
Also $\{a:\mathscr{P}_\epsilon a=0\}=\mathscr{K}_{\mathscr{P}_0}$.
Indeed, the inclusion from right to left is immediate.
For the converse, the pure pairing at $\mathscr{I}$ for $\mathscr{P}_\epsilon$ bounds below $\epsilon$ times that for $\mathscr{P}_0\mathscr{I}$; the latter has kernel $\mathscr{K}_{\mathscr{P}_0}$, by Lemma~\ref{lem:ub_hr_pure} applied to $\mathscr{P}_0$.
We have
\begin{equation}\label{eqn:ub_hr_perturbed_index}
 \operatorname{ind}_{-}(\mathscr{S}_\epsilon)\leq m-\dim \mathscr{K}_{\mathscr{P}_0}.
\end{equation}
This bound follows from the induction hypothesis for the perturbed factors, whose product has annihilator $\mathscr{K}_{\mathscr{P}_0}$ on $(1,0)$-forms.

Choose a complement $E$ of $\mathscr{K}_{\mathscr{P}_0}$ in $\mathscr{K}_{\mathscr{P}}$, and define $b:=\dim E=\dim \mathscr{K}_{\mathscr{P}}-\dim \mathscr{K}_{\mathscr{P}_0}$.
For $a\in E$, $\mathscr{P} a=0$ implies that $xa\in\ker\mathscr{S}$.
Furthermore,
\begin{equation}\label{eqn:ub_perturbed_form_restriction}
 \mathscr{S}_\epsilon(xa,xa')=-\epsilon J(a,a'),\qquad
 J(a,a'):=\operatorname{dens}(ia\bar a'\mathscr{P}_0\mathscr{I} x^{\nu-1}).
\end{equation}
The form $J$ is positive definite on $E$.
In fact, the pure pairing for $\mathscr{P}_\epsilon x^{\nu-1}$ has kernel $\mathscr{K}_{\mathscr{P}_0}$ by Lemma~\ref{lem:ub_hr_pure}; its restriction to $E$ equals $\epsilon J$, because $\mathscr{P} a=0$ there.
This also proves that $a\mapsto xa$ is injective on $E$.

Let $\mathscr{V}_-$ be a maximal negative definite subspace for $\mathscr{S}$.
Since $xE\subseteq\ker\mathscr{S}$, the sum $\mathscr{V}_-+xE$ is direct.
In a fixed basis of $\mathscr{V}_-$ and a basis of $xE$ rescaled by $\epsilon^{-1/2}$, the matrix of $\mathscr{S}_\epsilon$ converges to
\[
 \begin{pmatrix}\mathscr{S}|_{\mathscr{V}_-}&0\\0&-J|_E\end{pmatrix}.
\]
Eq.~\eqref{eqn:ub_perturbed_form_restriction} gives the lower-right block after rescaling. The cross terms before rescaling are $O(\epsilon)$, since $\mathscr{S}$ vanishes on its kernel and $\mathscr{S}_\epsilon-\mathscr{S}$ is linear in $\epsilon$.
The limiting matrix is negative definite, so
$\operatorname{ind}_{-}(\mathscr{S}_\epsilon)\geq \operatorname{ind}_{-}(\mathscr{S})+b$ for all sufficiently small $\epsilon>0$.
Combining this with Eq.~\eqref{eqn:ub_hr_perturbed_index} gives
\[
 \operatorname{ind}_{-}(\mathscr{S})\leq m-\dim \mathscr{K}_{\mathscr{P}_0}-b=m-\dim \mathscr{K}_{\mathscr{P}},
\]
as required.
\end{proof}

We now translate the sign inequality for primitive forms into a bound on derivatives of the mixed determinant. Its gradient can be singular, so the estimate uses the inverse on the range of the gradient.

\begin{lemma}[A quadratic bound for the third-derivative sum]\label{lem:ub_contraction}
Let $m,h,\mathscr{U}_1,\ldots,\mathscr{U}_h$ and $\mathscr{D}$ be as in Lemma~\ref{lem:ub_hyp}, with $\mathscr{D}$ nonzero and $\nu:=m-h\geq3$. Let $\mathscr{T}_0\in\operatorname{Hyp}(\mathscr{D})$ and ${\Xi}:=\nabla \mathscr{D}(\mathscr{T}_0)$. Let $f_1,\ldots,f_m$ be an orthonormal basis of $\C^m$, let $Z_1,\ldots,Z_m$ be arbitrary complex $m\times m$ matrices, and define
\begin{equation*}
w:=\sum_{b=1}^m(D_{Z_b}{\Xi})f_b,\qquad
\chi:=\sum_{a=1}^m\sum_{b=1}^m f_a^*(D_{Z_a^*}D_{Z_b}{\Xi})f_b .
\end{equation*}
All derivatives of $\Xi$ are taken before evaluation at $\mathscr{T}_0$.
Let $\Xi^\dagger$ denote the Moore--Penrose inverse.
\begin{enumerate}[label=\textup{(\alph*)},ref=\alph*,nosep]
\item\label{lem:ub_contraction_a} $\Xi\succeq0$.
\item\label{lem:ub_contraction_b} $w\in\operatorname{ran}\Xi$.
\item\label{lem:ub_contraction_c} $\displaystyle\chi\leq\frac{\nu-2}{\nu-1}w^*\Xi^\dagger w$.
\end{enumerate}
\end{lemma}

\begin{proof}

{\bf Proof of Part (a).} Let $\mathscr{T}_1$ vary over $\operatorname{Hyp}(\mathscr{D})$. For every $\eta\in\C^m$, we have $\eta^*\nabla \mathscr{D}(\mathscr{T}_1)\eta=D_{\eta \eta^*}\mathscr{D}(\mathscr{T}_1)=\nu\cdot\widetilde{\mathscr{D}}(\eta \eta^*,\mathscr{T}_1,\ldots,\mathscr{T}_1)\geq0$ by Lemma~\ref{lem:ub_hyp}. Consequently $\nabla \mathscr{D}(\mathscr{T}_1)\succeq0$, and in particular ${\Xi}\succeq0$.

{\bf Proof of Part (b).} Fix $\mathscr{T}_1\in\operatorname{Hyp}(\mathscr{D})$. If $\eta\in\ker {\Xi}$, choose $\lambda>0$ with $\mathscr{T}_0-\lambda \mathscr{T}_1\in\operatorname{Hyp}(\mathscr{D})$.
We have
\begin{equation*}
0=D_{\eta\eta^*}\mathscr{D}(\mathscr{T}_0)\geq\lambda^{\nu-1}D_{\eta\eta^*}\mathscr{D}(\mathscr{T}_1)\geq0.
\end{equation*}
The first step follows from $\Xi \eta=0$. The second step follows by expanding $\mathscr{T}_0=(\mathscr{T}_0-\lambda \mathscr{T}_1)+\lambda \mathscr{T}_1$ by multilinearity in the last $\nu-1$ arguments of $\widetilde{\mathscr{D}}(\eta\eta^*,\mathscr{T}_0,\ldots,\mathscr{T}_0)$ and retaining the term with $\lambda \mathscr{T}_1$ in every one of those arguments. Positivity of the polarization makes each discarded term nonnegative. The last step follows from $\nabla\mathscr{D}(\mathscr{T}_1)\succeq0$.

Thus $\eta^*\nabla \mathscr{D}(\mathscr{T}_1)\eta=0$, and since $\nabla \mathscr{D}(\mathscr{T}_1)\succeq0$ we get $\eta^*\nabla \mathscr{D}(\mathscr{T}_1)=0$ throughout the cone. Differentiation and complex linearity imply $\eta^*(D_{M}{\Xi})=0$ for every matrix $M$, hence $\eta^*w=0$. Since this holds for every $\eta\in\ker {\Xi}$ and ${\Xi}$ is Hermitian, $w\in\operatorname{ran} {\Xi}$.

{\bf Proof of Part (c).} Let $e^1,\ldots,e^m$ be dual to $f_1,\ldots,f_m$, so $e^a(f_b)=\delta_{ab}$. Let $\mathscr{P}$ and $\mathscr{L}$ be as in Lemma~\ref{lem:ub_li}.
We have
\begin{equation}\label{eqn:ub_li}
\psi\mathscr{L}\mathscr{A}(\mathscr{T}_0)=0,\quad \psi\in\mathscr{F}^{2,1}
\quad\Longrightarrow\quad \operatorname{dens}(i\psi\bar\psi\mathscr{L})\leq0 .
\end{equation}
This implication is the primitive sign inequality of Lemma~\ref{lem:ub_li}.
For every $\eta\in\C^m$, define $\mathscr{F}:=\sum_{b=1}^m e^b\wedge\mathscr{A}(Z_b)$ and $\ell_\eta:=\sum_{b=1}^m \eta_b e^b$.
We have
\begin{equation}\label{eqn:ub_three}
\begin{aligned}
\operatorname{dens}(i\mathscr{F}\overline{\mathscr{F}}\mathscr{L})&=(\nu-3)!\chi,\\
\operatorname{dens}(i\mathscr{F}\overline{\ell_\eta}\mathscr{L}\mathscr{A}(\mathscr{T}_0))&=(\nu-2)!\eta^*w,\\
\operatorname{dens}(i\ell_\eta\overline{\ell_\eta}\mathscr{L}\mathscr{A}(\mathscr{T}_0)^2)&=(\nu-1)!\eta^*{\Xi}\eta .
\end{aligned}
\end{equation}
The three identities follow by expanding the exterior products and differentiating $\mathscr{D}$. In the first identity, the products $\mathscr{A}(f_bf_a^*)\mathscr{A}(Z_b)\mathscr{A}(Z_a^*)$ give the terms of $\chi$ because $D_{f_bf_a^*}\mathscr{D}(\mathscr{T}_0)=f_a^*\Xi f_b=\Xi_{ab}$.

Define $y_*:={\Xi}^\dagger w/(\nu-1)$ and $\psi:=\mathscr{F}-\mathscr{A}(\mathscr{T}_0)\ell_{y_*}$. The second identity of Eq.~\eqref{eqn:ub_three} and the polarized third identity give, for every $\eta\in\C^m$,
\begin{equation*}
\operatorname{dens}(i\psi\overline{\ell_\eta}\mathscr{L}\mathscr{A}(\mathscr{T}_0))=(\nu-2)!\eta^*w-(\nu-1)!\eta^*{\Xi}y_*=(\nu-2)!\eta^*(w-{\Xi}{\Xi}^\dagger w)=0 ,
\end{equation*}
where the last step follows from $w\in\operatorname{ran} {\Xi}$. Thus $\psi$ pairs to zero against each $\mathscr{A}(\mathscr{T}_0)\ell_\eta$. Exterior duality makes $\psi$ primitive, that is $\psi\mathscr{L}\mathscr{A}(\mathscr{T}_0)=0$, since the pairing with every $\ell_\eta$ tests the entire exterior product $(\mathscr{F}-\mathscr{A}(\mathscr{T}_0)\ell_{y_*})\mathscr{L}\mathscr{A}(\mathscr{T}_0)$. Expanding the square $\operatorname{dens}(i\psi\bar\psi\mathscr{L})$, which is nonpositive by Eq.~\eqref{eqn:ub_li}, gives
\begin{equation*}
0\geq\operatorname{dens}(i\psi\bar\psi\mathscr{L})=(\nu-3)!\chi-2(\nu-2)!\operatorname{Re}(y_*^*w)+(\nu-1)!y_*^*{\Xi}y_*=(\nu-3)!\chi-(\nu-1)!y_*^*{\Xi}y_* ,
\end{equation*}
where the second step follows from Eq.~\eqref{eqn:ub_three}, and the third step follows from $y_*^*w=(\nu-1)y_*^*{\Xi}y_*$, which holds because $w\in\operatorname{ran} {\Xi}$. Therefore
\begin{equation*}
(\nu-3)!\chi\leq (\nu-1)!y_*^*{\Xi}y_*
=\frac{(\nu-1)!}{(\nu-1)^2}w^*{\Xi}^\dagger w,
\end{equation*}
which is part~(\ref{lem:ub_contraction_c}).
\end{proof}

\subsection{Matrix gradient comparison}

The matrix comparison involves a determinant differentiated along pairs of rank-one directions. Each pair contributes to a covariance map whose quadratic form will also be used after projection onto a hyperplane.

\begin{lemma}[Quadratic form of the covariance map]\label{lem:ub_pair}
Let $\mathscr{Q}$ be a finite-dimensional complex Hilbert space, let $M\geq0$, and for $i\in[M]$ let $a_i,b_i\in \mathscr{Q}$ be arbitrary vectors and $\lambda_i\geq0$. The two vectors of a pair can be dependent, and the planes of different pairs can overlap. For matrices $\mathscr{H},{\mathscr{B}_{\nabla}}$ on $\mathscr{Q}$ define
\begin{align*}
\mathscr{G}(\mathscr{H})&:=\prod_{i=1}^M(1-\lambda_iD_{a_i a_i^*}D_{b_i b_i^*})\det \mathscr{H},\\
\mathscr{C}({\mathscr{B}_{\nabla}})&:=\sum_{i=1}^M \lambda_i[(b_i^*{\mathscr{B}_{\nabla}} b_i)a_i a_i^*+(a_i^*{\mathscr{B}_{\nabla}} a_i)b_i b_i^*-(a_i^*{\mathscr{B}_{\nabla}} b_i)a_i b_i^*-(b_i^*{\mathscr{B}_{\nabla}} a_i)b_i a_i^*].
\end{align*}
We call $\mathscr{G}$ the pair polynomial and $\mathscr{C}$ the covariance map of the data $(a_i,b_i,\lambda_i)_{i\in[M]}$.

For $v\in \mathscr{Q}$, define $s_i:=v^*a_i$ and $t_i:=v^*b_i$. Then
\begin{equation*}
v^*\mathscr{C}({\mathscr{B}_{\nabla}})v=\sum_{i=1}^M \lambda_i(s_i b_i-t_i a_i)^*{\mathscr{B}_{\nabla}}(s_i b_i-t_i a_i).
\end{equation*}
In particular $\mathscr{C}({\mathscr{B}_{\nabla}})\succeq0$ for ${\mathscr{B}_{\nabla}}\succeq0$.
\end{lemma}

\begin{proof}
We have $v^*a_i a_i^*v=|s_i|^2$, $v^*b_i b_i^*v=|t_i|^2$, $v^*a_ib_i^*v=s_i\bar{t}_i$ and $v^*b_ia_i^*v=t_i\bar{s}_i$. Hence the $i$-th term of $v^*\mathscr{C}({\mathscr{B}_{\nabla}})v$ equals
\begin{equation*}
\lambda_i[|s_i|^2b_i^*{\mathscr{B}_{\nabla}}b_i+|t_i|^2a_i^*{\mathscr{B}_{\nabla}}a_i-s_i\bar{t}_ia_i^*{\mathscr{B}_{\nabla}}b_i-\bar{s}_it_ib_i^*{\mathscr{B}_{\nabla}}a_i]
=\lambda_i(s_i b_i-t_i a_i)^*{\mathscr{B}_{\nabla}}(s_i b_i-t_i a_i),
\end{equation*}
by expansion. Summing over $i\in[M]$ gives the claim.
\end{proof}

To apply the mixed determinant estimates to the pair polynomial, we introduce one auxiliary coordinate for each pair. On this larger space the pair polynomial is a mixed derivative of a single determinant evaluated at a block-diagonal matrix.

\begin{lemma}[Auxiliary lift]\label{lem:ub_lift}
Let the Hilbert space $\mathscr{Q}$, the data $(a_i,b_i,\lambda_i)_{i\in[M]}$, and the pair polynomial $\mathscr{G}$ be defined as in Lemma~\ref{lem:ub_pair}. Let $r:=\dim \mathscr{Q}$ and let $e_1,\ldots,e_M$ be the standard basis of $\C^M$. On $\mathscr{Q}\oplus\C^M$ define, for $i\in[M]$ and for matrices $\mathscr{H}$ on $\mathscr{Q}$,
\[
\mathscr{U}_i:=\sqrt{\lambda_i}(a_i a_i^*+b_i b_i^*)\oplus e_i e_i^*,\qquad
\operatorname{Lift}(\mathscr{H}):=(\mathscr{H}-\sum_{i=1}^M\sqrt{\lambda_i}(a_i a_i^*+b_i b_i^*))\oplus I_M,
\]
and let $\mathscr{D}:=D_{\mathscr{U}_1}\cdots D_{\mathscr{U}_M}\det$ and $\Pi_{\mathscr{Q}}:=I_{\mathscr{Q}}\oplus0$. Then the following hold.
\begin{enumerate}[label=\textup{(\alph*)},ref=\alph*,nosep]
\item\label{lem:ub_lift_a} Every $\mathscr{U}_i$ is positive semidefinite, $\mathscr{D}$ is homogeneous of degree $r$, $\mathscr{D}(\Pi_{\mathscr{Q}})=1$, and $\mathscr{D}(\operatorname{Lift}(\mathscr{H}))=\mathscr{G}(\mathscr{H})$ for every matrix $\mathscr{H}$ on $\mathscr{Q}$.
\item\label{lem:ub_lift_b} If $r\geq1$, then for every Hermitian $\mathscr{H}$ the polynomial $t\mapsto \mathscr{G}(\mathscr{H}+tI)$ is monic of degree $r$ and has only real roots.
\item\label{lem:ub_lift_c} At every block-diagonal point $Y:=Y_1\oplus Y_2$ of $\mathscr{Q}\oplus\C^M$, the two off-diagonal blocks of $\nabla \mathscr{D}(Y)$ vanish.
\end{enumerate}
\end{lemma}

\begin{proof}

{\bf Proof of Part (a).} Each $\mathscr{U}_i$ is a direct sum of positive semidefinite matrices. The determinant on $\mathscr{Q}\oplus\C^M$ has degree $r+M$, and $\mathscr{D}$ is obtained from it by $M$ differentiations. For every matrix $Y$ we have $\mathscr{D}(Y)=\partial_{\eta_1}\cdots\partial_{\eta_M}\det(Y+\sum_{i=1}^M\eta_i\mathscr{U}_i)|_{\eta=0}$. Define $\Delta_i:=D_{a_i a_i^*}+D_{b_i b_i^*}$. For a matrix $\mathscr{H}$ on $\mathscr{Q}$,
\begin{align*}
\det(\operatorname{Lift}(\mathscr{H})+\sum_{i=1}^M\eta_i\mathscr{U}_i)
&=\prod_{i=1}^M(1+\eta_i)\cdot\det(\mathscr{H}+\sum_{i=1}^M(\eta_i-1)\sqrt{\lambda_i}(a_i a_i^*+b_i b_i^*))\\
&=\prod_{i=1}^M(1+\eta_i)\exp((\eta_i-1)\sqrt{\lambda_i}\Delta_i)\det \mathscr{H} ,
\end{align*}
where the first step follows from the block-diagonal form of the argument, and the second step is Taylor's formula for the polynomial $\det$.
We have
\begin{equation*}
\mathscr{D}(\operatorname{Lift}(\mathscr{H}))=\prod_{i=1}^M(1+\sqrt{\lambda_i}\Delta_i)\exp(-\sqrt{\lambda_i}\Delta_i)\det \mathscr{H} .
\end{equation*}
This equality follows by differentiating once in each $\eta_i$ at $\eta=0$. The product rule applied to $(1+\eta_i)\exp((\eta_i-1)\sqrt{\lambda_i}\Delta_i)$ gives the $i$-th factor.
The determinant is affine along every rank-one direction, so $D_{a_i a_i^*}^2$ and $D_{b_i b_i^*}^2$ annihilate the determinant and, since all these operators commute, all its derivatives. Acting on the determinant and its derivatives we therefore have $\Delta_i^3=0$ and $\Delta_i^2=2D_{a_i a_i^*}D_{b_i b_i^*}$, and $(1+x)\exp(-x)=1-x^2/2+O(x^3)$ gives $(1+\sqrt{\lambda_i}\Delta_i)\exp(-\sqrt{\lambda_i}\Delta_i)=1-\lambda_iD_{a_i a_i^*}D_{b_i b_i^*}$. This is the required product, so $\mathscr{D}(\operatorname{Lift}(\mathscr{H}))=\mathscr{G}(\mathscr{H})$. Finally
\begin{equation*}
\det(\Pi_{\mathscr{Q}}+\sum_{i=1}^M\eta_i\mathscr{U}_i)=\prod_{i=1}^M\eta_i\cdot\det(I_{\mathscr{Q}}+\sum_{i=1}^M\eta_i\sqrt{\lambda_i}(a_i a_i^*+b_i b_i^*)),
\end{equation*}
and selecting all auxiliary coordinates, that is differentiating once in each $\eta_i$ at $\eta=0$, gives $\mathscr{D}(\Pi_{\mathscr{Q}})=\det I_{\mathscr{Q}}=1$.

{\bf Proof of Part (b).} By part~(\ref{lem:ub_lift_a}), $\mathscr{D}$ is nonzero. The matrix $\Pi_{\mathscr{Q}}$ is positive semidefinite, so it lies in the closure of $\operatorname{Hyp}(\mathscr{D})$ by Lemma~\ref{lem:ub_hyp}. Since $\mathscr{D}(\Pi_{\mathscr{Q}})=1$ and the boundary of $\operatorname{Hyp}(\mathscr{D})$ lies in the zero set of $\mathscr{D}$ by Lemma~\ref{lem:ub_hyp}, $\Pi_{\mathscr{Q}}$ is interior, that is $\Pi_{\mathscr{Q}}\in\operatorname{Hyp}(\mathscr{D})$. Hyperbolicity in the direction $\Pi_{\mathscr{Q}}$, Lemma~\ref{lem:ub_hyp}, gives real-rootedness of $t\mapsto \mathscr{D}(\operatorname{Lift}(\mathscr{H})+t\Pi_{\mathscr{Q}})$ for Hermitian $\mathscr{H}$. Since $\operatorname{Lift}(\mathscr{H})+t\Pi_{\mathscr{Q}}=\operatorname{Lift}(\mathscr{H}+tI)$, part~(\ref{lem:ub_lift_a}) gives $\mathscr{D}(\operatorname{Lift}(\mathscr{H})+t\Pi_{\mathscr{Q}})=\mathscr{G}(\mathscr{H}+tI)$. This polynomial has degree $r$ in $t$ with leading coefficient $\mathscr{D}(\Pi_{\mathscr{Q}})=1$.

{\bf Proof of Part (c).} For real $\theta$ let $U_\theta:=e^{i\theta}I_{\mathscr{Q}}\oplus I_M$. Since every $\mathscr{U}_i$ is block diagonal, $U_\theta \mathscr{U}_iU_\theta^*=\mathscr{U}_i$, hence $\det(U_\theta YU_\theta^*+\sum_{i=1}^M\eta_i\mathscr{U}_i)=\det(Y+\sum_{i=1}^M\eta_i\mathscr{U}_i)$ and $\mathscr{D}(U_\theta YU_\theta^*)=\mathscr{D}(Y)$ for every matrix $Y$. Conjugation by $U_\theta$ fixes block-diagonal matrices and multiplies the two off-diagonal blocks by $e^{i\theta}$ and $e^{-i\theta}$. Let $Y$ be block diagonal and let $C$ be supported in one off-diagonal block. Then the polynomial $s\mapsto \mathscr{D}(Y+sC)$ is invariant under $s\mapsto e^{\pm i\theta}s$ for all $\theta$, so it is constant and $\tr[\nabla \mathscr{D}(Y)C]=D_C\mathscr{D}(Y)=0$. Since $C$ is arbitrary in either off-diagonal block, both off-diagonal blocks of $\nabla \mathscr{D}(Y)$ vanish.
\end{proof}

The induction on dimension requires a formula relating the pair polynomial to its compression to a hyperplane. Expanding along a unit normal also identifies the corresponding column of the gradient.

\begin{lemma}[Block formulas for the pair polynomial and its gradient]\label{lem:ub_cofactor}
Let $\mathscr{G}$ and $\mathscr{C}$ be as in Lemma~\ref{lem:ub_pair}, let $r:=\dim \mathscr{Q}\ge2$,
and let $\mathscr{H}$ be Hermitian on $\mathscr{Q}$.
Let $v\in \mathscr{Q}$ be a unit vector, define $r_\perp:=\dim v^\perp=r-1$, and decompose
\begin{equation*}
\mathscr{H}=\begin{pmatrix}\ell&y^*\\ y&X_\perp\end{pmatrix},\qquad
a_i=(s_i,a'_i),\qquad b_i=(t_i,b'_i)
\end{equation*}
in $\mathscr{Q}=\C v\oplus v^\perp$, where $\ell:=v^*\mathscr{H}v$, $s_i:=v^*a_i$ and $t_i:=v^*b_i$. Let $\mathscr{G}_\perp$ and $\mathscr{C}'$ be the pair polynomial and covariance map of the projected data $(a'_i,b'_i,\lambda_i)_{i\in[M]}$ on $v^\perp$. Unless an argument is shown, evaluate $\mathscr{G}_\perp$ and its derivatives at $X_\perp$.

 Fix an orthonormal basis $c_1,\ldots,c_{r_\perp}$ of $v^\perp$. Define $f_i:=a'_i\bar{s}_i$, $g_i:=b'_i\bar{t}_i$, and
\begin{equation*}
\begin{aligned}
\mathscr{T}&:=\sum_{i=1}^M \lambda_i(|s_i|^2D_{b'_i(b'_i)^*}+|t_i|^2D_{a'_i(a'_i)^*}),\\
Z_b&:=\sum_{i=1}^M \lambda_i((f_i)_b b'_i(b'_i)^*+(g_i)_b a'_i(a'_i)^*)\qquad\text{for }b\in[r_\perp],\\
\mathscr{O}&:=\sum_{i=1}^M \lambda_i(f_i g_i^*+g_i f_i^*),
\end{aligned}
\end{equation*}
where $(f_i)_b:=c_b^*f_i$ and $(g_i)_b:=c_b^*g_i$. Define
\begin{equation*}
w:=\sum_{b=1}^{r_\perp}(D_{Z_b}\nabla\mathscr{G}_\perp)c_b,\qquad \chi:=\sum_{a=1}^{r_\perp}\sum_{b=1}^{r_\perp} c_a^*(D_{Z_a^*}D_{Z_b}\nabla\mathscr{G}_\perp)c_b ,
\end{equation*}
the derivatives being taken before evaluation at $X_\perp$.
\begin{enumerate}[label=\textup{(\alph*)},ref=\alph*,nosep]
\item\label{lem:ub_cofactor_a} The scalar cofactor identity is
\[
 \mathscr{G}(\mathscr{H})=\ell\mathscr{G}_\perp-\mathscr{T}\mathscr{G}_\perp+\tr[(\nabla\mathscr{G}_\perp)\mathscr{O}]-y^*(\nabla\mathscr{G}_\perp)y+2\operatorname{Re}(y^*w)-\chi.
\]
\item\label{lem:ub_cofactor_b} $v^*\nabla\mathscr{G}(\mathscr{H})v=\mathscr{G}_\perp$.
\item\label{lem:ub_cofactor_c} $(I_{\mathscr{Q}}-vv^*)\nabla\mathscr{G}(\mathscr{H})v=w-(\nabla\mathscr{G}_\perp)y$.
\end{enumerate}
\end{lemma}
\begin{proof}

{\bf Proof of Part (a).} On the determinant the product defining $\mathscr{G}$ equals $\exp(-\sum_{i=1}^M \lambda_iD_{a_i a_i^*}D_{b_i b_i^*})$, since the square of each rank-one directional derivative kills the determinant and all its derivatives. Keep the lower column $y$ and the upper row $\zeta^{\mathsf T}$ independent during differentiation. The undifferentiated determinant is $\ell\det X_\perp-\zeta^{\mathsf T}\operatorname{adj}(X_\perp)y$. Each $D_{a_i a_i^*}$ splits into $|s_i|^2\partial_\ell+D_{a'_i(a'_i)^*}+f_i\cdot\partial_y+\bar f_i\cdot\partial_\zeta$, and likewise $D_{b_i b_i^*}$ splits into $|t_i|^2\partial_\ell+D_{b'_i(b'_i)^*}+g_i\cdot\partial_y+\bar g_i\cdot\partial_\zeta$. All operators commute. The pure $X_\perp$ part gives $\ell\mathscr{G}_\perp-\zeta^{\mathsf T}(\nabla\mathscr{G}_\perp)y$. The surviving $\partial_\ell$ term gives $-\mathscr{T}\mathscr{G}_\perp$. The mixed $\partial_{\zeta_a}\partial_{y_b}$ term gives $\sum_{a=1}^{r_\perp}\sum_{b=1}^{r_\perp}\mathscr{O}_{ba}(\nabla\mathscr{G}_\perp)_{ab}$. The first derivatives in $y,\zeta$ translate each $y_b$ by $-D_{Z_b}$ and each $\zeta_a$ by $-D_{Z_a^*}$. Expanding this bilinear expression gives the identity in part~(\ref{lem:ub_cofactor_a}) at $\zeta=\bar y$. The products involving $\partial_\ell$ and another nonphysical derivative, or two derivatives on the same row or column, annihilate the initial polynomial.

{\bf Proof of Part (b).} Differentiating the scalar identity in $\ell$ gives $v^*\nabla\mathscr{G}(\mathscr{H})v=\mathscr{G}_\perp$.

{\bf Proof of Part (c).} Differentiating in the upper row $\zeta^{\mathsf T}$ before evaluating at $\zeta=\bar y$ gives $(I_{\mathscr{Q}}-vv^*)\nabla\mathscr{G}(\mathscr{H})v=w-(\nabla\mathscr{G}_\perp)y$.

\end{proof}

We now combine the expansion along a unit vector with the third-derivative bound. The goal is to find a region where the pair polynomial stays positive and its logarithmic gradient admits a matrix upper bound.

\begin{lemma}[Positivity and a logarithmic gradient bound for the pair polynomial]\label{lem:ub_comparison}
Let the Hilbert space $\mathscr{Q}$, the data $(a_i,b_i,\lambda_i)_{i\in[M]}$, the pair polynomial $\mathscr{G}$, and the covariance map $\mathscr{C}$ be defined as in Lemma~\ref{lem:ub_pair}. Let ${\mathscr{B}_{\nabla}}\succ0$ and let $\mathscr{H}$ be a Hermitian matrix on $\mathscr{Q}$ satisfying
$
\mathscr{H}\succeq {\mathscr{B}_{\nabla}}^{-1}+\mathscr{C}({\mathscr{B}_{\nabla}}) 
$. 
\begin{enumerate}[label=\textup{(\alph*)},ref=\alph*,nosep]
\item\label{lem:ub_comparison_a} $\mathscr{G}(\mathscr{H})>0$.
\item\label{lem:ub_comparison_b} If $\dim \mathscr{Q}\geq1$, then $0\prec\nabla\log\mathscr{G}(\mathscr{H})\preceq\mathscr{B}_{\nabla}$.
\end{enumerate}
\end{lemma}

\begin{proof}

{\bf Proof of Part (a).} We prove both parts by simultaneous induction on $r:=\dim \mathscr{Q}$, first treating ${\mathscr{B}_{\nabla}}=I$ in each dimension. For $r=0$ the empty determinant is one, so $\mathscr{G}=1$. For $r=1$ every paired second derivative of the determinant is zero, so $\mathscr{G}(\mathscr{H})=\mathscr{H}$ and $\nabla\log \mathscr{G}(\mathscr{H})=1/\mathscr{H}$ as scalars, and $\mathscr{H}\succeq I+\mathscr{C}(I)\succeq I$ gives the assertion, where $\mathscr{C}(I)\succeq0$ by Lemma~\ref{lem:ub_pair}.

For the induction step take $r\geq2$. Let $v\in \mathscr{Q}$ be a unit vector, define $r_\perp:=\dim v^\perp=r-1$, and decompose
\begin{equation*}
\mathscr{H}=\begin{pmatrix}\ell&y^*\\ y&X_\perp\end{pmatrix},\qquad
a_i=(s_i,a'_i),\qquad b_i=(t_i,b'_i)
\end{equation*}
in $\mathscr{Q}=\C v\oplus v^\perp$, where $\ell:=v^*\mathscr{H}v$, $s_i:=v^*a_i$ and $t_i:=v^*b_i$. Let $\mathscr{G}_\perp$ and $\mathscr{C}'$ be the pair polynomial and covariance map of the projected data $(a'_i,b'_i,\lambda_i)_{i\in[M]}$ on $v^\perp$. Unless an argument is shown, evaluate $\mathscr{G}_\perp$ and its derivatives at $X_\perp$.

Let $v'\in v^\perp$ and define $s'_i:=v'^*a_i=v'^*a'_i$ and $t'_i:=v'^*b_i=v'^*b'_i$. Then
\begin{equation*}
v'^*\mathscr{C}'(I)v'=\sum_{i=1}^M\lambda_i\|s'_ib'_i-t'_ia'_i\|^2\leq\sum_{i=1}^M\lambda_i\|s'_ib_i-t'_ia_i\|^2=v'^*\mathscr{C}(I)v' ,
\end{equation*}
where the first and third steps follow from Lemma~\ref{lem:ub_pair}, and the second step follows because $s'_ib'_i-t'_ia'_i$ is the orthogonal projection of $s'_ib_i-t'_ia_i$ onto $v^\perp$. For the compressed data, we have
\begin{equation}\label{eqn:ub_ind}
\mathscr{G}_\perp>0\qquad\text{and}\qquad 0\prec\nabla\mathscr{G}_\perp\preceq\mathscr{G}_\perp I .
\end{equation}
Both bounds follow from the induction hypothesis on $v^\perp$. Indeed, compressing $\mathscr{H}\succeq I+\mathscr{C}(I)$ to $v^\perp$ and using the preceding covariance inequality gives $X_\perp\succeq I+\mathscr{C}'(I)$.

Use $\mathscr{T},Z_b,\mathscr{O},w,\chi$ from Lemma~\ref{lem:ub_cofactor}. Its three identities hold for each choice of $v$.

Since $\nabla\log\mathscr{G}_\perp=(\nabla\mathscr{G}_\perp)/\mathscr{G}_\perp$, the first two derivative terms combine into a single square.
\begin{equation}\label{eqn:ub_square}
\begin{aligned}[b]
\frac{\mathscr{T}\mathscr{G}_\perp-\tr[(\nabla\mathscr{G}_\perp)\mathscr{O}]}{\mathscr{G}_\perp}
&=\sum_{i=1}^M \lambda_i(s_i b'_i-t_i a'_i)^*(\nabla\log\mathscr{G}_\perp)(s_i b'_i-t_i a'_i)\\
&\leq\sum_{i=1}^M \lambda_i\|s_i b'_i-t_i a'_i\|^2
=v^*\mathscr{C}(I)v ,
\end{aligned}
\end{equation}
where the first step follows from $D_{b'_i(b'_i)^*}\mathscr{G}_\perp=(b'_i)^*(\nabla\mathscr{G}_\perp)b'_i$, $D_{a'_i(a'_i)^*}\mathscr{G}_\perp=(a'_i)^*(\nabla\mathscr{G}_\perp)a'_i$ and the definitions of $\mathscr{O}$, $f_i$ and $g_i$, the second step follows from $0\preceq \nabla\log\mathscr{G}_\perp\preceq I$, which is Eq.~\eqref{eqn:ub_ind}, and the third step follows from Lemma~\ref{lem:ub_pair}, because $s_i b'_i-t_i a'_i$ is the full vector $s_i b_i-t_i a_i$ with its zero $v$ coordinate removed.

Assume $r_\perp\geq3$. Apply Lemma~\ref{lem:ub_lift} to the projected data on $v^\perp$. This gives positive semidefinite directions $\mathscr{U}_i$ on $v^\perp\oplus\C^M$, one auxiliary coordinate for each of the $M$ pairs, the shifted points $\operatorname{Lift}(\cdot)$, and the polynomial $\mathscr{D}:=\prod_{i=1}^MD_{\mathscr{U}_i}\det$ of degree $r_\perp$, which is nonzero because $\mathscr{D}(\Pi_{v^\perp})=1$, with $\mathscr{D}(\operatorname{Lift}(Y))=\mathscr{G}_\perp(Y)$ identically in $Y$. Along $X_\perp+\rho I$, $\rho\geq0$, the compressed hypothesis holds, so the induction hypothesis gives strict positivity $\mathscr{D}(\operatorname{Lift}(X_\perp)+\rho\Pi_{v^\perp})=\mathscr{G}_\perp(X_\perp+\rho I)>0$. For large $\rho$ the point $\operatorname{Lift}(X_\perp)+\rho\Pi_{v^\perp}$ is positive definite, hence in $\operatorname{Hyp}(\mathscr{D})$ by Lemma~\ref{lem:ub_hyp}. This puts $\operatorname{Lift}(X_\perp)$ in the required hyperbolicity cone $\operatorname{Hyp}(\mathscr{D})$. Since $\mathscr{D}(\operatorname{Lift}(Y))=\mathscr{G}_\perp(Y)$ identically, the physical block of $\nabla \mathscr{D}(\operatorname{Lift}(Y))$ is $\nabla \mathscr{G}_\perp(Y)$ for every $Y$, and at $Y=X_\perp$ it is $\nabla\mathscr{G}_\perp$. By Lemma~\ref{lem:ub_lift}(\ref{lem:ub_lift_c}), the physical--auxiliary entries of the gradient vanish identically along physical block variations. Extend the $Z_b$ by zero on auxiliary coordinates and define $Z_b:=0$ for auxiliary indices. Then the gradient $\nabla \mathscr{D}(\operatorname{Lift}(X_\perp))$ is block diagonal with physical block $\nabla\mathscr{G}_\perp\succ0$, the vector of Lemma~\ref{lem:ub_contraction} is $w$ extended by zero, and the scalar of Lemma~\ref{lem:ub_contraction} is $\chi$.
We have
\begin{equation}\label{eqn:ub_sbound}
\chi\leq\frac{r_\perp-2}{r_\perp-1}w^*(\nabla\mathscr{G}_\perp)^{-1}w\qquad\text{when }r_\perp\geq3 .
\end{equation}
This bound follows from Lemma~\ref{lem:ub_contraction}(\ref{lem:ub_contraction_c}) for the lifted data, with $m=r_\perp+M$, $h=M$, and $\nu=r_\perp$.

The identities in Lemma~\ref{lem:ub_cofactor} and the bounds in Eq.~\eqref{eqn:ub_square} and Eq.~\eqref{eqn:ub_sbound} hold for every unit vector $v$. Since $a_i a_i^*$ and $b_i b_i^*$ are Hermitian, $\lambda_i$ is real and the determinant is real on Hermitian matrices, $\mathscr{G}$ is real on Hermitian matrices, so $\tr[\nabla \mathscr{G}(\mathscr{H})K]=D_K\mathscr{G}(\mathscr{H})$ is real for every Hermitian $K$, and $\nabla \mathscr{G}(\mathscr{H})$ is Hermitian. Now take $v$ to be a largest-eigenvalue direction of $\nabla \mathscr{G}(\mathscr{H})$, before division by $\mathscr{G}$.
For $r_\perp\geq3$ the last three terms of the identity in Lemma~\ref{lem:ub_cofactor}(\ref{lem:ub_cofactor_a}) satisfy
\begin{equation*}
\begin{aligned}
-y^*(\nabla\mathscr{G}_\perp)y+2\operatorname{Re}(y^*w)-\chi
 &=y^*(\nabla\mathscr{G}_\perp)y-\chi\\
 &\geq y^*(\nabla\mathscr{G}_\perp)y-\frac{r_\perp-2}{r_\perp-1}y^*(\nabla\mathscr{G}_\perp)y=\frac{y^*(\nabla\mathscr{G}_\perp)y}{r_\perp-1}\geq0.
\end{aligned}
\end{equation*}
The first step follows from $w=(\nabla\mathscr{G}_\perp)y$ by Lemma~\ref{lem:ub_cofactor}(\ref{lem:ub_cofactor_c}), since the choice of $v$ gives $(I_{\mathscr{Q}}-vv^*)\nabla\mathscr{G}(\mathscr{H})v=0$. The second step follows from Eq.~\eqref{eqn:ub_sbound}. The third step follows from $1-(r_\perp-2)/(r_\perp-1)=1/(r_\perp-1)$. The last step follows from $\nabla\mathscr{G}_\perp\succ0$ and $r_\perp\geq3$.

For every $r_\perp\geq1$, we have
\begin{equation}\label{eqn:ub_compressed_polynomial_bound}
\mathscr{G}(\mathscr{H})\geq \ell\mathscr{G}_\perp-\mathscr{T}\mathscr{G}_\perp+\tr[(\nabla\mathscr{G}_\perp)\mathscr{O}]\geq (\ell-v^*\mathscr{C}(I)v)\mathscr{G}_\perp\geq \mathscr{G}_\perp>0.
\end{equation}
The first step follows from Lemma~\ref{lem:ub_cofactor}(\ref{lem:ub_cofactor_a}) and the nonnegativity of the last three terms. For $r_\perp\geq3$, the preceding display gives this bound. For $r_\perp\in\{1,2\}$, all third derivatives of $\mathscr{G}_\perp$ vanish, so $\chi=0$ and the three terms sum to $y^*(\nabla\mathscr{G}_\perp)y\geq0$. The second step follows from Eq.~\eqref{eqn:ub_square}, the third step follows from $\mathscr{H}\succeq I+\mathscr{C}(I)$, and the last step follows from the induction hypothesis.

For general ${\mathscr{B}_{\nabla}}\succ0$, apply the positivity just proved to ${\mathscr{B}_{\nabla}}^{1/2}\mathscr{H}{\mathscr{B}_{\nabla}}^{1/2}$ and the pairs ${\mathscr{B}_{\nabla}}^{1/2}a_i$, ${\mathscr{B}_{\nabla}}^{1/2}b_i$. Their variance matrix at $I$ is ${\mathscr{B}_{\nabla}}^{1/2}\mathscr{C}({\mathscr{B}_{\nabla}}){\mathscr{B}_{\nabla}}^{1/2}$, so the hypothesis $\mathscr{H}\succeq {\mathscr{B}_{\nabla}}^{-1}+\mathscr{C}({\mathscr{B}_{\nabla}})$ becomes ${\mathscr{B}_{\nabla}}^{1/2}\mathscr{H}{\mathscr{B}_{\nabla}}^{1/2}\succeq I+{\mathscr{B}_{\nabla}}^{1/2}\mathscr{C}({\mathscr{B}_{\nabla}}){\mathscr{B}_{\nabla}}^{1/2}$. Let $\mathscr{G}_{\mathscr{B}_{\nabla}}$ denote the transformed polynomial.
We have
\begin{equation}\label{eqn:ub_pair_polynomial_congruence}
 \mathscr{G}_{\mathscr{B}_{\nabla}}({\mathscr{B}_{\nabla}}^{1/2}\mathscr{H}{\mathscr{B}_{\nabla}}^{1/2})=\det({\mathscr{B}_{\nabla}})\mathscr{G}(\mathscr{H}).
\end{equation}
This identity follows from $\det({\mathscr{B}_{\nabla}}^{1/2}\mathscr{H}{\mathscr{B}_{\nabla}}^{1/2})=\det({\mathscr{B}_{\nabla}})\det \mathscr{H}$ by applying the paired directional derivatives in the transformed directions.
Hence $\mathscr{G}(\mathscr{H})>0$.

{\bf Proof of Part (b).} For ${\mathscr{B}_{\nabla}}=I$ the case $r=1$ was proved above. For $r\ge2$, use the largest-eigenvalue direction $v$ from part~(\ref{lem:ub_comparison_a}). The largest eigenvalue of $\nabla \mathscr{G}(\mathscr{H})$ equals $v^*\nabla\mathscr{G}(\mathscr{H})v=\mathscr{G}_\perp\leq \mathscr{G}(\mathscr{H})$ by Eq.~\eqref{eqn:ub_compressed_polynomial_bound}, so $\nabla \mathscr{G}(\mathscr{H})\preceq \mathscr{G}(\mathscr{H})I$. For every unit vector $v$, Lemma~\ref{lem:ub_cofactor}(\ref{lem:ub_cofactor_b}) gives $v^*\nabla\mathscr{G}(\mathscr{H})v=\mathscr{G}_\perp>0$, proving $\nabla \mathscr{G}(\mathscr{H})\succ0$. Dividing by $\mathscr{G}(\mathscr{H})$ gives $0\prec\nabla\log \mathscr{G}(\mathscr{H})\preceq I$.

For general ${\mathscr{B}_{\nabla}}\succ0$, we have
\begin{equation*}
{\mathscr{B}_{\nabla}}^{1/2}\nabla\log \mathscr{G}_{\mathscr{B}_{\nabla}}({\mathscr{B}_{\nabla}}^{1/2}\mathscr{H}{\mathscr{B}_{\nabla}}^{1/2}){\mathscr{B}_{\nabla}}^{1/2}=\nabla\log \mathscr{G}(\mathscr{H}).
\end{equation*}
This equality follows by taking logarithms in Eq.~\eqref{eqn:ub_pair_polynomial_congruence}, differentiating in $\mathscr{H}$, and using the trace pairing.
Congruence sends the gradient bound $0\prec\nabla\log \mathscr{G}_{\mathscr{B}_{\nabla}}\preceq I$ back to $0\prec\nabla\log \mathscr{G}(\mathscr{H})\preceq {\mathscr{B}_{\nabla}}$.
\end{proof}

We return to the doubled polynomial by placing the two vectors of each pair in separate copies of the original space. The comparison for the pair polynomial then gives a condition ensuring that a scalar lies above the largest root.

\begin{lemma}[Comparison for the doubled polynomial]\label{lem:ub_doubled_comparison}
Let $d\ge1$ and $n\ge0$ be integers. Let $u_1,\ldots,u_n\in\C^d$, and let $\xi_1,\ldots,\xi_n$ be independent finitely supported real random variables.
For $i\in[n]$, define $A_i:=u_i u_i^*$, $\tau_i:=\sqrt{\Var[\xi_i]}$, and $B_i:=\tau_i A_i$. Let $H$, $P$, $G$, $G_x$, and $\mathscr{V}$ be defined as in Definition~\ref{def:doubled_polynomial} for these matrices $B_i$. Let $r$ be the largest root of $P$. Suppose $g\succ0$ is Hermitian and $xI_d\succeq g^{-1}+\mathscr{V}(g)$.
\begin{enumerate}[label=\textup{(\alph*)},ref=\alph*,nosep]
\item\label{lem:ub_doubled_comparison_a} $x>r$.
\item\label{lem:ub_doubled_comparison_b} $0\prec G_x\preceq g$.
\end{enumerate}
\end{lemma}
\begin{proof}

{\bf Proof of Part (a).} On $\C^d\oplus\C^d$, define
$a_i:=(u_i,0)$, $b_i:=(0,u_i)$, and $\lambda_i:=\tau_i^2$, and let
$\mathscr{G},\mathscr{C}$ be as in Lemma~\ref{lem:ub_pair}. Then
\begin{equation}\label{eqn:ub_doubled_dictionary}
\begin{aligned}
 \mathscr{G}(X\oplus X)&=H(X),\\
 \mathscr{C}(g\oplus g)&=\mathscr{V}(g)\oplus\mathscr{V}(g),\\
 \nabla\log \mathscr{G}(X\oplus X)&=G(X)\oplus G(X)\quad(H(X)>0).
\end{aligned}
\end{equation}
To prove the first identity, let $\partial_i^{(1)}$ and $\partial_i^{(2)}$
differentiate the two arguments of $\det(X_1)\det(X_2)$ in direction $A_i$.
Restricting to $X_1=X_2=X$ makes $D_{B_i}$ act as
$\tau_i(\partial_i^{(1)}+\partial_i^{(2)})$. Rank one makes
$(\partial_i^{(1)})^2$ and $(\partial_i^{(2)})^2$ annihilate this product
and all its derivatives. Hence $D_{B_i}^2/2$ acts as
$\tau_i^2\partial_i^{(1)}\partial_i^{(2)}$, proving the first identity.
For the second identity the cross terms in $\mathscr{C}(g\oplus g)$ vanish,
and each remaining block equals
$\sum_i\tau_i^2(u_i^*gu_i)A_i=\sum_iB_igB_i=\mathscr{V}(g)$.

Define $\mathscr{B}_{\nabla}:=g\oplus g$. For every $x'\ge x$,
\[
 x'I_{2d}\succeq\mathscr{B}_{\nabla}^{-1}+\mathscr{C}(\mathscr{B}_{\nabla}).
\]
Lemma~\ref{lem:ub_comparison} gives $P(x')=\mathscr{G}(x'I_{2d})>0$ for all such
$x'$, so the largest root $r$ satisfies $r<x$.

{\bf Proof of Part (b).} For the third identity, conjugating by
$e^{i\theta}I_d\oplus I_d$ preserves $\mathscr{G}$ and fixes every block-diagonal
argument. Differentiation in either off-diagonal block shows that the
off-diagonal gradient blocks vanish there. Swapping the two copies of
$\C^d$ also preserves $\mathscr{G}$, so its two diagonal gradient blocks at
$X\oplus X$ coincide. Differentiating $\mathscr{G}(X\oplus X)=H(X)$ shows that
each equals $\nabla H(X)/2$. Divide by $H(X)$.
Applying the gradient bound of Lemma~\ref{lem:ub_comparison} at $x$ and using Eq.~\eqref{eqn:ub_doubled_dictionary} proves
$0\prec G_x\preceq g$.
\end{proof}

\subsection{Selection from the original supports}

It remains to pass from a root bound for an average polynomial to a choice of coefficients. The first step is to select one polynomial in a convex combination without increasing the largest root.

\begin{lemma}[Selecting a polynomial by its largest root]\label{lem:ub_interlacing_selection}
Let $f_1,\ldots,f_k$ be monic polynomials of the same degree $q\ge2$.
Suppose every convex combination of them is real-rooted.
For $\alpha_j\ge0$ with $\sum_j\alpha_j=1$, define
$f:=\sum_j\alpha_j f_j$. Then some $j$ with $\alpha_j>0$ satisfies
\[
 \lambda_{\max}(f_j)\le\lambda_{\max}(f).
\]
\end{lemma}
\begin{proof}
Discard indices with $\alpha_j=0$.
Lemma~\ref{lem:preli_common_interlacing} gives a degree-$(q-1)$ polynomial
interlacing all the $f_j$.
Let $t$ be its largest root. Every $f_j$ has all but its largest root at
most $t$, and its largest root is at least $t$. Hence $f_j(t)\le0$ and
$f(t)\le0$, so $a:=\lambda_{\max}(f)\ge t$.

For every $\epsilon>0$, one has $f(a+\epsilon)>0$, and therefore
$f_j(a+\epsilon)>0$ for some $j$.
Since $a+\epsilon>t$ and all other roots of $f_j$ are at most $t$, this
implies $\lambda_{\max}(f_j)<a+\epsilon$.
Let $\epsilon$ decrease to zero. Finiteness of the family supplies one
index occurring along a sequence, and its largest root is at most $a$.
\end{proof}

We apply the selection lemma one coefficient at a time to conditional expectations of the determinant product. Once all coefficients are fixed, the largest root is the operator norm of the centered matrix sum.

\begin{lemma}[A largest-root bound for discrepancy on the original supports]\label{lem:ub_support_selection}
Let $d\ge1$ and $n\ge0$ be integers. Let $u_1,\ldots,u_n\in\C^d$, and let $\xi_1,\ldots,\xi_n$ be independent finitely supported real random variables.
For $i\in[n]$, define $A_i:=u_i u_i^*$, $\tau_i:=\sqrt{\Var[\xi_i]}$, and $B_i:=\tau_i A_i$. Let $\mu_i:=\E[\xi_i]$ and let $P$ be the polynomial in Definition~\ref{def:doubled_polynomial} for these $B_i$.
There are $\varepsilon_i\in\supp(\xi_i)$ such that
\[
 \|\sum_i(\varepsilon_i-\mu_i)A_i\|
 \le\lambda_{\max}(P).
\]
\end{lemma}
\begin{proof}
The rank-one property makes each determinant affine in each scalar
coefficient.
Let $M$ be Hermitian and let $\zeta_i$ be independent centered variables
with variances $v_i$. Define
\[
 Q(x,z):=\det(xI_d+M+\sum_i z_i A_i)
          \det(xI_d-M+\sum_i z_i A_i).
\]
We have
\begin{equation}\label{eqn:ub_expectation_identity}
 \E[\det(xI_d+M+\sum_i\zeta_i A_i)\det(xI_d-M-\sum_i\zeta_i A_i)]=\prod_i(1-\tfrac{v_i}{2}\partial_{z_i}^2)Q(x,z)\vert_{z=0}.
\end{equation}
This identity follows by taking expectations one index at a time, using independence. With the other variables fixed, write the two determinant factors as $a+zb$ and $c+ze$. Then $\E[(a+\zeta_i b)(c-\zeta_i e)]=ac-v_i be$, which equals $((1-v_i\partial_z^2/2)(a+zb)(c+ze))|_{z=0}$. The differential operators commute.
Lemma~\ref{lem:ub_stability} shows that this is monic and real-rooted of
degree $2d$. At $M=0$, $\zeta_i=\xi_i-\mu_i$, and $v_i=\tau_i^2$,
Eq.~\eqref{eqn:ub_expectation_identity} is exactly $P(x)$.

Consider the finite tree that selects one outcome from each original
support in turn. At each node, attach the conditional expectation of
\[
 \det(xI_d+S)\det(xI_d-S),\qquad
 S:=\sum_i(\xi_i-\mu_i)A_i,
\]
with previously chosen outcomes fixed. The node polynomial is the convex
combination of its child polynomials with the original probabilities.
An arbitrary convex combination of the children changes only the
distribution of the next variable on its original support.
Center each remaining variable at its current mean $m_i$, and absorb
both the previously fixed contributions and
$\sum_i(m_i-\mu_i)A_i$ into the Hermitian offset $M$.
The remaining centered variables are independent. Consequently
Eq.~\eqref{eqn:ub_expectation_identity} and Lemma~\ref{lem:ub_stability} show
that every convex combination of the child polynomials is real-rooted.

Apply Lemma~\ref{lem:ub_interlacing_selection} at each node to choose a
child whose largest root is no greater than its parent's.
The tree is finite, so this gives a leaf with largest root at most
$\lambda_{\max}(P)$.
At a leaf, $S$ is Hermitian and the roots of
$\det(xI_d+S)\det(xI_d-S)$ are the eigenvalues of $S$ and their
negatives. Its largest root is therefore $\|S\|$, which proves the lemma.
\end{proof}

 \section{Lower bound for the KLS formulation}\label{sec:lower_bound}

\subsection{Main result}

We prove a lower bound for the KLS formulation of Kadison-Singer problem. 
\begin{theorem}\label{thm:lower_main}
Let $\Disc(A;\xi)$ and $\sigma(A;\xi)$ be defined as Eq.~\eqref{eq:main}.
For every $0<c<2$, there exist finite $d,n$ and real vectors $u_1,\ldots,u_n\in\R^d$ such that
\[
 \Disc(A;\xi)>c\sigma(A;\xi).
\]
Here $A_i:=u_i u_i^*$ and $\xi_1,\ldots,\xi_n$ are independent symmetric signs. Consequently $C_0\geq2$, even when all coefficient supports are
$\{-1,1\}$ and all
vectors are real.
\end{theorem}

\begin{proof}
Define $\mathrm{Cat}_k:=\frac{1}{k+1}\binom{2k}{k}$. Fix $k\geq1$, $0<\delta<1$, and an integer $\alpha>32\log9/\delta^2$, to be chosen below. For each positive integer $d$, define $n:=\alpha d$, let $G:=[g_1\ \cdots\ g_n]\in\R^{d\times n}$ have independent standard real Gaussian entries, and define $u_i:=g_i/\sqrt d$ and $A_i:=u_i u_i^*$. Let $\xi_1,\ldots,\xi_n$ be independent symmetric signs.
For these symmetric signs, we have
\[
 \Disc(A;\xi)=\min_{\varepsilon\in\{-1,1\}^n}
 \|\sum_{i=1}^n\varepsilon_iA_i\|,\qquad
 \sigma(A;\xi)^2=\|\sum_{i=1}^n A_i^2\|.
\]
The first identity follows from the definition of $\Disc(A;\xi)$ and $\E[\xi_i]=0$. The second follows from the definition of $\sigma(A;\xi)$ and $\Var[\xi_i]=1$.

With probability tending to one, we have
\[
 \Disc(A;\xi)\geq (\mathrm{Cat}_k/2)^{1/(2k)}\sqrt\alpha.
\]
This bound follows by applying $d^{-1}\tr[S_\varepsilon(G)^{2k}]\leq\|S_\varepsilon(G)\|^{2k}$ to each signing in Lemma~\ref{lem:lower_uniform} and taking the $2k$-th root.
With probability tending to one, we also have
\begin{equation}\label{eqn:lower_ratio}
 \frac{\Disc(A;\xi)}{\sigma(A;\xi)}\geq
 \frac{(\mathrm{Cat}_k/2)^{1/(2k)}}{1+\delta}.
\end{equation}
This inequality follows by dividing the preceding discrepancy bound by the upper bound $\sigma(A;\xi)\leq(1+\delta)\sqrt{\alpha}$ from Lemma~\ref{lem:lower_cov}(\ref{lem:lower_cov_c}).
The bounds $4^k/((k+1)(2k+1))\leq \mathrm{Cat}_k\leq4^k$ give
$(\mathrm{Cat}_k/2)^{1/(2k)}\to2$.
Given $c<2$, first choose $k$, then $\delta>0$ small enough so the
right side of Eq.~\eqref{eqn:lower_ratio} exceeds $c$, then fix an integer
$\alpha>32\log9/\delta^2$, and finally choose sufficiently large $d$.
The intersection of the required events has positive probability, so
at least one finite deterministic realization has the claimed property.
Gaussian columns are nonzero almost surely, hence its matrices have
rank exactly one. Since $c<2$ was arbitrary, $C_0\geq2$.
\end{proof}

\subsection{Elementary probabilistic ingredients}

The squared length of a standard Gaussian vector has a chi-square distribution. We use its tails and moments to control vector lengths, and Gaussian concentration to control the signed trace moments.

\begin{lemma}\label{lem:lower_gauss} Let $Z$ have the chi-square distribution with $q$ degrees of freedom.
\begin{enumerate}[label=\textup{(\alph*)},ref=\alph*,nosep]
\item\label{lem:lower_gauss_a} If $X$ is a standard real Gaussian vector and $f$ is $L$-Lipschitz for Euclidean distance, then for every $t>0$,
\[
 \Pr[f(X)\leq\E[f(X)]-t]\leq\exp(-\tfrac{t^2}{2L^2}).
\]
\item\label{lem:lower_gauss_b} For $0<t<1$, $\Pr[|Z/q-1|>t]\leq2e^{-qt^2/8}$.
\item\label{lem:lower_gauss_c} For $r\in\mathbb N$, $\displaystyle\E[Z^r]=\prod_{j=0}^{r-1}(q+2j)$.
\end{enumerate}
\end{lemma}

\begin{proof}

{\bf Proof of Part (a).} Let $\gamma$ denote standard Gaussian measure. Gaussian concentration follows from its
logarithmic Sobolev inequality
\begin{equation}\label{eqn:lower_gaussian_log_sobolev}
 \operatorname{Ent}_\gamma(h)\leq
 \frac12\int\frac{\|\nabla h\|^2}{h}\,\d\gamma.
\end{equation}
One derivation uses the Ornstein--Uhlenbeck semigroup
$P_s h(x):=\E[h(e^{-s}x+\sqrt{1-e^{-2s}}X)]$.
We have
\[
 \operatorname{Ent}_\gamma(h)=
 \int_0^\infty\int\frac{\|\nabla P_s h\|^2}{P_s h}\,\d\gamma\,\d s.
\]
This identity follows by integrating $-\frac{\d}{\d s}\operatorname{Ent}_\gamma(P_s h)$ from zero to infinity. Gaussian integration by parts and invariance of $\gamma$ give the integrand, and $P_s h\to\int h\,\d\gamma$ gives zero limiting entropy.
For each $s\geq0$, the inner integral is at most
\[
 e^{-2s}\int \|\nabla h\|^2/h\,\d\gamma.
\]
This bound follows from $\nabla P_s h=e^{-s}P_s\nabla h$, weighted Cauchy--Schwarz, and invariance of $\gamma$.
Integration gives the claimed
inequality, first for smooth bounded positive functions, and then by
approximation. Apply Eq.~\eqref{eqn:lower_gaussian_log_sobolev} to $h:=e^{\lambda f}$.
For $\psi(\lambda):=\log\E[e^{\lambda f}]$ this says
$\lambda\psi'(\lambda)-\psi(\lambda)\leq\lambda^2L^2/2$.
Integration and the limit at zero give
$\E[e^{\lambda(f-\E[f])}]\leq e^{\lambda^2L^2/2}$.
Chernoff's inequality applied to $-f$ proves the concentration statement.
Smoothing and truncation cover all Lipschitz functions.

{\bf Proof of Part (b).} The moment generating function is
$\E[e^{sZ}]=(1-2s)^{-q/2}$ for $s<1/2$.
Optimizing the Chernoff bound yields exponents
$-q(t-\log(1+t))/2$ for the upper tail and
$-q(-t-\log(1-t))/2$ for the lower tail.
Both are at most $-qt^2/8$ for $0<t<1$.

{\bf Proof of Part (c).} Differentiating $(1-2s)^{-q/2}$ $r$ times at $s=0$ gives $\E[Z^r]=\prod_{j=0}^{r-1}(q+2j)$.
\end{proof}

For the Gaussian construction, the variance parameter depends on both the sample covariance and the largest column norm. Bounding these quantities together gives the denominator in the discrepancy ratio.

\begin{lemma}\label{lem:lower_cov}
Fix $0<\delta<1$ and an integer $\alpha$ such that
$b:=\alpha\delta^2/32-\log9>0$.
Let $n:=\alpha d$ and let $G:=[g_1\ \cdots\ g_n]\in\R^{d\times n}$ have
independent $N(0,1)$ entries. Let $\sigma(A;\xi)$ be defined as Eq.~\eqref{eq:main}.
\begin{enumerate}[label=\textup{(\alph*)},ref=\alph*,nosep]
\item\label{lem:lower_cov_a} The sample covariance satisfies $\displaystyle\Pr[\|\tfrac1nGG^*-I_d\|>\delta]\leq q_d:=2e^{-bd}$.
\item\label{lem:lower_cov_b} The column norms satisfy $\displaystyle\Pr[\max_{i\in[n]}\tfrac{\|g_i\|^2}{d}>1+\delta]\leq 2\alpha d e^{-d\delta^2/8}$.
\item\label{lem:lower_cov_c} For $u_i:=g_i/\sqrt d$ and $A_i:=u_i u_i^*$, and independent symmetric signs $\xi_1,\ldots,\xi_n$, with probability tending to one as $d\to\infty$, $\sigma(A;\xi)^2\leq\alpha(1+\delta)^2$.
\end{enumerate}
\end{lemma}

\begin{proof}

{\bf Proof of Part (a).} A maximal $1/4$-separated subset $\mathscr{N}_d$ of the real unit sphere
is a $1/4$-net of size at most $9^d$, by disjoint-ball volume comparison.
For any symmetric $B$,
$\|B\|\leq2\max_{x\in\mathscr{N}_d}|x^*Bx|$: approximate a unit
eigenvector attaining $\|B\|$, and bound the two error terms by
$\|B\|/4$ each.
For each fixed unit vector $x$, $\|G^*x\|^2$ is chi-square with $n$
degrees of freedom. Lemma~\ref{lem:lower_gauss}(\ref{lem:lower_gauss_b}), with $t=\delta/2$, and a
union bound over the net prove part~(\ref{lem:lower_cov_a}).

{\bf Proof of Part (b).} Applying Lemma~\ref{lem:lower_gauss}(\ref{lem:lower_gauss_b}) to each column with $q=d$ and $t=\delta$, and taking a union bound over the $n=\alpha d$ columns, proves part~(\ref{lem:lower_cov_b}).

{\bf Proof of Part (c).} With probability tending to one, we have
\[
 \sum_{i=1}^n A_i^2=\sum_{i=1}^n\|u_i\|^2u_i u_i^*
 \preceq (\max_{i\in[n]}\|u_i\|^2)\frac{GG^*}{d}
 \preceq\alpha(1+\delta)^2 I_d.
\]
The first step follows from $A_i=u_i u_i^*$ and $u_i^*u_i=\|u_i\|^2$.
The second step follows by bounding each $\|u_i\|^2$ by the maximum, since $u_i u_i^*\succeq0$ and $\sum_{i=1}^n u_i u_i^*=GG^*/d$.
The last step follows from $n=\alpha d$ and the bounds $GG^*/n\preceq(1+\delta)I_d$ and $\max_{i\in[n]}\|u_i\|^2\leq1+\delta$, which hold simultaneously with probability tending to one by parts~(\ref{lem:lower_cov_a}) and~(\ref{lem:lower_cov_b}).
Taking operator norms gives $\sigma(A;\xi)^2=\|\sum_{i=1}^n A_i^2\|\leq\alpha(1+\delta)^2$, since $\Var[\xi_i]=1$ for every $i$.
\end{proof}

\subsection{A moment lower bound for every signing}

For a fixed signing, an even trace moment gives a lower bound on the operator norm of the signed sum. We first estimate the expected trace moment by counting Gaussian pairings whose contributions are independent of the signs.

\begin{lemma}\label{lem:lower_wick}
Let $d,n,k$ be positive integers, let $G\in\R^{d\times n}$ have
independent $N(0,1)$ entries, and let $\varepsilon\in\{-1,1\}^n$ be
deterministic. Define
\[
 S_\varepsilon(G):=\frac1dG\operatorname{diag}(\varepsilon)G^*=\sum_{i=1}^n\varepsilon_i A_i,\qquad A_i:=g_i g_i^*/d,
\]
where $g_i$ is column $i$ of $G$. Define $\mathrm{Cat}_k:=\frac{1}{k+1}\binom{2k}{k}$. Then
\begin{equation*}
 \E[\frac1d\tr[S_\varepsilon(G)^{2k}]]\geq \mathrm{Cat}_k(n/d)^k.
\end{equation*}
\end{lemma}

\begin{proof}
Let $m:=2k$. The normalized trace $d^{-1}\tr[S_\varepsilon(G)^m]$ equals
\begin{equation}\label{eqn:lower_traceexpand}
 d^{-m-1}\sum_{a_1,\ldots,a_m=1}^d
 \sum_{i_1,\ldots,i_m=1}^n
 \prod_{\ell=1}^m\varepsilon_{i_\ell}
 G_{a_\ell i_\ell}G_{a_{\ell+1}i_\ell},
 \qquad a_{m+1}:=a_1.
\end{equation}
This equality follows by writing the trace as a cyclic product of matrix entries and substituting $S_\varepsilon(G)=d^{-1}G\operatorname{diag}(\varepsilon)G^*$.
The real Gaussian Wick formula expands the expectation of the $2m$
entries into a sum over pairings, with each pair imposing equality of
the two row indices and of the two column indices. The formula follows
directly by differentiating the Gaussian moment generating function
$\E[e^{\langle t,X\rangle}]=e^{\|t\|^2/2}$.

After summing over indices, each pairing contributes a nonnegative term. Its row constraints contribute $d^r$
for some $r$. Let $\mathscr{Q}$ be the partition of $[m]$ into classes
imposed by its column constraints; their contribution is
\[
 \prod_{B\in\mathscr{Q}}\sum_{i=1}^n\varepsilon_i^{|B|}.
\]
Each even-sized class contributes $n$ and each odd-sized class
contributes $s:=\sum_{i=1}^n\varepsilon_i$. The number of odd-sized classes
is even because $m$ is even. Thus the product is nonnegative, even
when $s<0$. Distinct classes are summed independently because they may be assigned the same column index.

We may therefore retain only selected pairings. Label the two factors
at position $\ell$ in Eq.~\eqref{eqn:lower_traceexpand} by $L_\ell$ and $R_\ell$.
For each noncrossing pairing $\pi$ of $[2k]$, pair $L_\ell$ with
$R_{\pi(\ell)}$ for all $\ell$. These are valid, distinct Wick
pairings of the $4k$ factors. Their column classes are the $k$ pairs
of $\pi$, giving $n^k$. Their row constraints are
$a_\ell=a_{\pi(\ell)+1}$, so they have $k+1$ free row classes.
Here indices are cyclic. The identity of $k+1$ follows by removing an
adjacent pair in the noncrossing pairing and inducting, starting with
two positions and two free rows.
There are $\mathrm{Cat}_k$ such noncrossing pairings: pairing the first position
with position $2j$ gives the recurrence
$\mathrm{Cat}_k=\sum_{j=1}^k \mathrm{Cat}_{j-1}\mathrm{Cat}_{k-j}$, $\mathrm{Cat}_0=1$.
Each retained contribution, including the normalization, is
$d^{-2k-1}d^{k+1}n^k=(n/d)^k$.
This proves the stated moment bound.
\end{proof}

\subsection{Making the estimate simultaneous over all signings}

The expectation bound holds for each fixed signing. To obtain a single family that works for every signing, we need a lower-tail probability small enough to sum over all $2^n$ choices.

\begin{lemma}\label{lem:lower_uniform}
Fix $k\geq1$, $0<\delta<1$, and an integer $\alpha$ satisfying the
condition of Lemma~\ref{lem:lower_cov}. Let $n:=\alpha d$ and let
$G\in\R^{d\times n}$ have independent $N(0,1)$ entries. Let $S_\varepsilon(G)$ and $\mathrm{Cat}_k$ be defined as in Lemma~\ref{lem:lower_wick}. Then, with
probability tending to one as $d\to\infty$,
\begin{equation*}
 \frac1d\tr[S_\varepsilon(G)^{2k}]\geq
 \frac12 \mathrm{Cat}_k\alpha^k
 \qquad\text{for every }\varepsilon\in\{-1,1\}^n.
\end{equation*}
\end{lemma}

\begin{proof}
Let $R:=\sqrt{\alpha(1+\delta)}$ and define the \emph{common} event
\[
 \mathscr{K}:=\{G:\|G\|\leq R\sqrt d\}.
\]
Lemma~\ref{lem:lower_cov} gives $\Pr[\mathscr{K}^c]\leq q_d$.
For every $G\in\R^{d\times n}$, define
$F_\varepsilon(G):=d^{-1}\tr[S_\varepsilon(G)^{2k}]$.
On $\mathscr{K}$, this function takes values in $[0,R^{4k}]$ and is Lipschitz for
Frobenius distance with constant
\begin{equation}\label{eqn:lower_l}
 L_d:=\frac{4kR^{4k-1}}d.
\end{equation}
In fact, for $G,H\in \mathscr{K}$,
\[
 \|S_\varepsilon(G)-S_\varepsilon(H)\|_F
 \leq\frac{2R}{\sqrt d}\|G-H\|_F.
\]
For $\|X\|,\|Y\|\leq R^2$, we have
\[
 |d^{-1}\tr[X^{2k}-Y^{2k}]|
 \leq\frac{2k}{\sqrt d}R^{4k-2}\|X-Y\|_F.
\]
This inequality follows by telescoping $X^{2k}-Y^{2k}$, cycling each trace, and applying $|\tr[UV]|\leq\|U\|_F\|V\|_F$ to the $2k$ terms. Together with the preceding bound for $S_\varepsilon(G)-S_\varepsilon(H)$, this proves Eq.~\eqref{eqn:lower_l}.

Extend the restriction $F_\varepsilon|_{\mathscr{K}}$ to all real $d\times n$
matrices by
\[
 \widehat F_\varepsilon(G):=
 \min\{R^{4k},\max\{0,
 \inf_{H\in \mathscr{K}}(F_\varepsilon(H)+L_d\|G-H\|_F)
 \}\}.
\]
This extension agrees with $F_\varepsilon$ on $\mathscr{K}$, is $L_d$-Lipschitz,
and takes values in $[0,R^{4k}]$. The standard infimum extension
properties follow immediately from the triangle inequality and the
Lipschitz property on $\mathscr{K}$.

The expectations satisfy
\begin{equation}\label{eqn:lower_error}
 \max_{\varepsilon\in\{-1,1\}^n}|\E[\widehat F_\varepsilon]-\E[F_\varepsilon]|=o(1)\qquad(d\to\infty).
\end{equation}
The two functions agree on $\mathscr{K}$. On $\mathscr{K}^c$, Cauchy--Schwarz bounds the contribution of $F_\varepsilon$ by $\E[F_\varepsilon^2]^{1/2}q_d^{1/2}$, and $\widehat F_\varepsilon$ contributes at most $R^{4k}q_d$.
Since $0\leq F_\varepsilon(G)\leq(\|G\|_F^2/d)^{2k}$ and $\|G\|_F^2$ has the chi-square distribution with $dn$ degrees of freedom, Lemma~\ref{lem:lower_gauss}(\ref{lem:lower_gauss_c}) gives $\E[F_\varepsilon^2]^{1/2}=O(d^{2k})$ uniformly in $\varepsilon$.
For fixed $k,\alpha,\delta$, $q_d$ decays exponentially in $d$, so both contributions tend to zero.

For all sufficiently large $d$ and every signing $\varepsilon$, we have
\[
 \Pr[\widehat F_\varepsilon<\frac12\mathrm{Cat}_k\alpha^k]
 \leq e^{-a d^2},\qquad
 a:=\frac{\mathrm{Cat}_k^2\alpha^{2k}}{512k^2R^{8k-2}}>0.
\]
This bound follows from Lemma~\ref{lem:lower_gauss}(\ref{lem:lower_gauss_a}) with $t=\mathrm{Cat}_k\alpha^k/4$ and Lipschitz constant $L_d$. Indeed, Lemma~\ref{lem:lower_wick} and Eq.~\eqref{eqn:lower_error} give $\E[\widehat F_\varepsilon]\geq\frac34\mathrm{Cat}_k\alpha^k$ uniformly in $\varepsilon$ for all sufficiently large $d$.
On $\mathscr{K}$ each $F_\varepsilon$ agrees with $\widehat F_\varepsilon$. Adding $\Pr[\mathscr{K}^c]$ to the union bound over all $2^n$ signings shows that the probability that the simultaneous bound fails is at most
\[
 q_d+\exp(\alpha d\log2-a d^2)=o(1).
\]
\end{proof}

\section{Lower bound for isotropic rank-one matrix signing}\label{sec:lower_bound_eps}

\subsection{Main result}

We now impose isotropy and prescribe the largest squared norm $\epsilon$. We ask how large the minimum over all signings can be on the $\sqrt{\epsilon}$ scale as $\epsilon$ tends to zero.

\begin{theorem}\label{thm:eps_main}
For every $0<c<2$, there is $\epsilon_0>0$ such that, for every
$0<\epsilon\leq\epsilon_0$, there are finite $d,n$ and real vectors
$u_1,\ldots,u_n\in\R^d$ satisfying
\[
 \sum_{i=1}^n u_i u_i^*=I_d,
 \qquad \max_{i\in[n]}\|u_i\|^2=\epsilon,
\]
for which
\[
 \|\sum_{i=1}^n \varepsilon_i u_i u_i^*\|
 >c\sqrt\epsilon
 \qquad\text{for every }\varepsilon\in\{-1,1\}^n.
\]
Consequently, the $\sqrt\epsilon$ order cannot be replaced by
$o(\sqrt\epsilon)$, and any uniform asymptotic leading coefficient in
the signing bound is at least $2$.
\end{theorem}

\begin{proof}
For real vectors $u_1,\ldots,u_n\in\R^d$, let $A_i:=u_i u_i^*$ and let $\xi_1,\ldots,\xi_n$ be independent symmetric signs. Then
\[
 \Disc(A;\xi)=\min_{\varepsilon\in\{-1,1\}^n}\|\sum_{i=1}^n\varepsilon_i A_i\|.
\]

Let $\mathrm{Cat}_k:=\frac{1}{k+1}\binom{2k}{k}$ and
$m_k:=(\mathrm{Cat}_k/2)^{1/(2k)}$. As shown in
Section~\ref{sec:lower_bound}, $m_k\to2$.
First choose $k\geq1$ and then $0<\delta<1$ so that
\begin{equation}\label{eqn:eps_parameter_margin}
 \frac{m_k\sqrt{1-\delta}}{(1+\delta)^{3/2}}>c.
\end{equation}
Define $\rho:=(1+\delta)/(1-\delta)$ and $a_{\mathrm{low}}:=m_k/(1+\delta)$.
By Eq.~\eqref{eqn:eps_parameter_margin}, $a_{\mathrm{low}}/\sqrt\rho>c$.
Choose $0<\epsilon_0<1$ sufficiently small that
\begin{equation}\label{eqn:eps_epsilon_threshold}
 \frac{a_{\mathrm{low}}}{\sqrt{\rho+\epsilon_0}}>c,
 \qquad
 \frac{\rho}{\epsilon_0}>\frac{32\log9}{\delta^2}.
\end{equation}

Fix any $0<\epsilon\leq\epsilon_0$ and define
$\alpha:=\lceil\rho/\epsilon\rceil$. This is an integer satisfying
$\alpha\delta^2/32-\log9>0$. Keep $k,\delta,\epsilon,\alpha$ fixed
while letting $d$ grow, and let $N:=\alpha d$.
Let $G:=[g_1\ \cdots\ g_N]\in\R^{d\times N}$ have independent standard
real Gaussian entries, and define $\widetilde u_i:=g_i/\sqrt d$ and $\widetilde A_i:=\widetilde u_i\widetilde u_i^*$. Let $\xi_1,\ldots,\xi_N$ be independent symmetric signs.
By parts~(\ref{lem:lower_cov_a}) and~(\ref{lem:lower_cov_b}) of Lemma~\ref{lem:lower_cov}, with probability tending to one,
\begin{equation}\label{eqn:eps_gaussian_covariance}
 \alpha(1-\delta)I_d\preceq H:=\frac1dGG^*
 \preceq\alpha(1+\delta)I_d,
 \qquad\max_{i\in[N]}\|\widetilde u_i\|^2\leq1+\delta.
\end{equation}
With probability tending to one, we also have
\begin{equation}\label{eqn:eps_gaussian_discrepancy}
 \Disc(\widetilde A;\xi)\geq m_k\sqrt\alpha.
\end{equation}
This inequality follows from the simultaneous moment bound in Lemma~\ref{lem:lower_uniform}. For each signing, $d^{-1}\tr[S^{2k}]\leq\|S\|^{2k}$, so taking the $2k$-th root gives the stated bound.
For all sufficiently large $d$, Eq.~\eqref{eqn:eps_gaussian_covariance} and Eq.~\eqref{eqn:eps_gaussian_discrepancy} hold simultaneously with positive probability. Fix one such realization with nonzero columns.

Apply Lemma~\ref{lem:eps_whitening} with
$h_-:=\alpha(1-\delta)$, $h_+:=\alpha(1+\delta)$, and $M:=1+\delta$.
The vectors $u_i:=H^{-1/2}\widetilde u_i$ and matrices $A_i:=u_i u_i^*$ satisfy
\begin{equation}\label{eqn:eps_normalized_estimates}
 \sum_{i=1}^N u_i u_i^*=I_d,\qquad
 \max_{i\in[N]}\|u_i\|^2\leq\frac{\rho}{\alpha}\leq\epsilon,
 \qquad \Disc(A;\xi)\geq\frac{a_{\mathrm{low}}}{\sqrt\alpha}.
\end{equation}
The ceiling choice gives $\alpha\epsilon\leq\rho+\epsilon$.
Consequently, Eq.~\eqref{eqn:eps_epsilon_threshold} and Eq.~\eqref{eqn:eps_normalized_estimates} give
\begin{equation}\label{eqn:eps_cap_comparison}
 \Disc(A;\xi)\geq\frac{a_{\mathrm{low}}\sqrt\epsilon}{\sqrt{\alpha\epsilon}}
 \geq\frac{a_{\mathrm{low}}\sqrt\epsilon}{\sqrt{\rho+\epsilon_0}}
 >c\sqrt\epsilon.
\end{equation}

To make the maximum squared norm exactly $\epsilon$, if necessary
adjoin one orthogonal coordinate. Let $q:=\lceil1/\epsilon\rceil$,
$r_j:=\epsilon$ for $j\in[q-1]$, and
$r_q:=1-(q-1)\epsilon$. Then $0<r_q\leq\epsilon$ and
$\sum_{j=1}^q r_j=1$. Extend the previous vectors by a zero last
coordinate and append $\sqrt{r_j}e_{d+1}$, $j\in[q]$.
The enlarged covariance is $I_{d+1}$, and its maximum squared vector
norm is exactly $\epsilon$ since $q\geq2$.
Every signed sum is block diagonal, with the previous signed sum as
its first block, so Eq.~\eqref{eqn:eps_cap_comparison} remains valid.
Since $c$ can be chosen arbitrarily close to $2$, any uniform asymptotic leading coefficient on the $\sqrt\epsilon$ scale is at least $2$.
\end{proof}

\subsection{Normalization by the covariance}

\begin{lemma}\label{lem:eps_whitening}
Let $\widetilde u_1,\ldots,\widetilde u_N\in\R^d$, define $\widetilde A_i:=\widetilde u_i\widetilde u_i^*$, and let
$H:=\sum_{i=1}^N\widetilde A_i$. Suppose that
$h_-I_d\preceq H\preceq h_+I_d$ for some $h_+,h_->0$ and that
$\max_{i\in[N]}\|\widetilde u_i\|^2\leq M$. Define $u_i:=H^{-1/2}\widetilde u_i$ and $A_i:=u_i u_i^*$, and let $\xi_1,\ldots,\xi_N$ be independent symmetric signs.
\begin{enumerate}[label=\textup{(\alph*)},ref=\alph*,nosep]
\item\label{lem:eps_whitening_a} $\displaystyle\sum_{i=1}^N u_i u_i^*=I_d$.
\item\label{lem:eps_whitening_b} $\displaystyle\max_{i\in[N]}\|u_i\|^2\leq\frac{M}{h_-}$.
\item\label{lem:eps_whitening_c} $\displaystyle\Disc(A;\xi)\geq\frac{\Disc(\widetilde A;\xi)}{h_+}$.
\end{enumerate}
\end{lemma}

\begin{proof}

{\bf Proof of Part (a).} By congruence, $\sum_{i=1}^N u_i u_i^*=H^{-1/2}HH^{-1/2}=I_d$.

{\bf Proof of Part (b).} For each $i\in[N]$,
$\|u_i\|^2=\widetilde u_i^*H^{-1}\widetilde u_i\leq\|\widetilde u_i\|^2/h_-\leq M/h_-$.

{\bf Proof of Part (c).} For each signing $\varepsilon$, let
$S_\varepsilon:=\sum_{i=1}^N\varepsilon_i A_i$. The identity
\[
 \sum_{i=1}^N\varepsilon_i\widetilde A_i=H^{1/2}S_\varepsilon H^{1/2}
\]
and submultiplicativity of the operator norm give
$\|\sum_{i=1}^N\varepsilon_i\widetilde A_i\|\leq h_+\|S_\varepsilon\|$.
Taking minima proves part~(\ref{lem:eps_whitening_c}).
\end{proof}

\section{Lower bound for the Weaver formulation}\label{sec:partition_lower_bounds}
\subsection{Main result}

For an isotropic family, the signed sum is twice the difference between the sum over the positive signs and $I_d/2$. This identity turns the signing lower bound into a lower bound for every two-part partition.

\begin{theorem}\label{thm:eps_partition} For every $0<c<2$ and every sufficiently small $\epsilon>0$, there are finite $d,n$ and vectors $u_1,\ldots,u_n\in\R^d$ with
\[
 \sum_{i=1}^n u_i u_i^*=I_d,\qquad \max_{i\in[n]}\|u_i\|^2=\epsilon,
\]
such that both of the following hold.
\begin{enumerate}[label=\textup{(\alph*)},ref=\alph*,nosep]
\item\label{thm:eps_partition_a} For every subset $S\subseteq[n]$,
\[
 \|\sum_{i\in S}u_i u_i^*-\tfrac12I_d\|>\tfrac c2\sqrt\epsilon.
\]
In particular, the asymptotic leading coefficient in a uniform Lyapunov subset-approximation bound is at least $1$, already for the target weights $t_i:=1/2$.
\item\label{thm:eps_partition_b} For every partition $[n]=S\sqcup S^c$,
\[
 \max\{\|\sum_{i\in S}u_i u_i^*\|,\|\sum_{i\in S^c}u_i u_i^*\|\}
 >\tfrac12+\tfrac c2\sqrt\epsilon.
\]
\end{enumerate}
\end{theorem}
\begin{proof}

{\bf Proof of Part (a).} Choose a family from Theorem~\ref{thm:eps_main}, and define $A_i:=u_i u_i^*$.
Define $\varepsilon_i:=1$ on $S$ and $\varepsilon_i:=-1$
on $S^c$. The signed sum satisfies
\begin{equation}\label{eqn:eps_subset_signing_identity}
 S_\varepsilon:=\sum_{i=1}^n\varepsilon_i A_i=2\sum_{i \in S} A_i-I_d.
\end{equation}
This identity follows by splitting the signed sum over $S$ and $S^c$ and using isotropy, $\sum_{i=1}^n A_i=I_d$.
Theorem~\ref{thm:eps_main} gives $\|S_\varepsilon\|>c\sqrt{\epsilon}$. Dividing by two gives the subset bound. Since $c$ can approach $2$, the asymptotic leading coefficient is at least $1$.

{\bf Proof of Part (b).} Both subset sums are positive semidefinite. By Eq.~\eqref{eqn:eps_subset_signing_identity}, they equal
$(I_d+S_\varepsilon)/2$ and $(I_d-S_\varepsilon)/2$. Their larger operator norm is
$1/2+\|S_\varepsilon\|/2$, proving part~(\ref{thm:eps_partition_b}).
\end{proof}

\bibliographystyle{alpha}
\bibliography{ref}

\section*{AI Usage Disclosure}
This is the second version of the paper. The first version of the paper can be found via this link: https://eprint.iacr.org/2026/2123.pdf. We used Claude Code Fable 5, ChatGPT Pro 5.6, and Codex Sol 5.6 in preparing the first version of this draft. We used Claude Code 5.5 and Codex Astra 6.0 in preparing the second version of this draft. We used these tools to generate major proof ideas for the upper bound. The hard instance for the lower bound was suggested by the human authors. AI came up with the calculations and proofs for the lower bounds. All of the proofs have been substantially rewritten by the authors. All of the proofs have been verified by different AI models and by human authors as well. The authors take full responsibility for the correctness of the proof.

\section*{Acknowledgements}
Part of the work was done while the first author was visiting Microsoft Research and was hosted by Victor Reis. The major insights into that hard instance for the lower bound came from personal communication with Victor Reis and Lichen Zhang. The title of this paper was suggested by Lichen Zhang.

\end{document}